%% file: main.tex
\documentclass[pdflatex,sn-mathphys-num]{sn-jnl}

\usepackage{graphicx}
\usepackage{multirow}
\usepackage{amsmath,amssymb,amsfonts}
\usepackage{amsthm}
\usepackage{mathrsfs}
\usepackage[title]{appendix}
\usepackage{xcolor}
\usepackage{textcomp}
\usepackage{manyfoot}
\usepackage{booktabs}
\usepackage{algorithm}
\usepackage{algorithmicx}
\usepackage{algpseudocode}
\usepackage{listings}
\usepackage{bm}
\usepackage{mathtools}

\theoremstyle{thmstyleone}
\newtheorem{theorem}{Theorem}
\newtheorem{proposition}[theorem]{Proposition}
\newtheorem{assumption}[theorem]{Assumption}
\newtheorem{lemma}[theorem]{Lemma}

\theoremstyle{thmstyletwo}

\theoremstyle{thmstylethree}
\newtheorem{definition}{Definition}

\newcommand{\argmin}{\mathop{\rm argmin}\limits}

\begin{document}

\title[Convergence Behavior of SBPG with Increasing Batch Sizes and Learning Rates]{On the Convergence Behavior of the Stochastic Bregman Proximal Gradient Method under Increasing Batch Sizes and Learning Rates}

\author*[1]{\fnm{Yukiya} \sur{Onodera}}\email{yukiya\_d@meiji.ac.jp}
\author[2]{\fnm{Hideaki} \sur{Iiduka}}\email{iiduka@cs.meiji.ac.jp}

\affil*[1]{\orgdiv{Computer Science Program, Graduate School of Science and Technology}, \orgname{Meiji University}, \orgaddress{\street{1-1-1 Higashimita, Tama-ku}, \city{Kawasaki-shi}, \postcode{214-8571}, \state{Kanagawa}, \country{Japan}}}
\affil[2]{\orgdiv{Department of Computer Science, School of Science and Technology}, \orgname{Meiji University}, \orgaddress{\street{1-1-1 Higashimita, Tama-ku}, \city{Kawasaki-shi}, \postcode{214-8571}, \state{Kanagawa}, \country{Japan}}}

\abstract{We consider a stochastic optimization problem that includes a nondifferentiable term. Problems in machine learning can be expressed as stochastic optimization problems, and the stochastic Bregman proximal gradient method is known as a method for solving them. This method can be analyzed without assuming Lipschitz continuity of the gradient, which often fails in machine learning problems. Since its performance depends on the batch size and the learning rate, we show the convergence rates of this method under four settings: (i) a constant batch size and a decaying learning rate, (ii) an increasing batch size and a decaying learning rate, (iii) a batch size and a learning rate that are both increased, and (iv) an increasing batch size and a learning rate that is decayed after warm-up. In (i), a variance term remains in the upper bound, whereas in (ii), the variance term approaches zero, and the expected squared norm of the stochastic Bregman gradient mapping approaches zero. In (iii), when the batch size and the learning rate are increased exponentially, this expected squared norm approaches zero faster than when they are increased polynomially. In (iv), a term determined by the length of the warm-up remains in the upper bound. As numerical results supporting the analysis, we also show that the norm of the stochastic Bregman gradient mapping and the objective function value with the diminishing learning rate are larger than those with the other learning rates.}



\maketitle

\section{Introduction}\label{sec:introduction}

\input{sections/01_introduction}

\section{Preliminaries}\label{sec:Preliminaries}

\input{sections/02_Preliminaries}

\section{Convergence Analysis}\label{ConvergenceAnalysis}

\input{sections/03_0_ConvergenceAnalysis}

\section{Numerical Experiments}\label{sec:NumericalExperiments}

\input{sections/04_0_NumericalExperiments}

\section{Conclusion}\label{sec:conclusion}

\input{sections/05_conclusion}

\backmatter

\bmhead{Supplementary information}

Not applicable.

\bmhead{Acknowledgements}

We are grateful to Naoki Sato, Kento Imaizumi and Hikaru Umeda for many helpful discussions. This research is partly supported by the computational resources of the high-speed scalar computing server (isc-iasrv) at Meiji University.

\section*{Statements and Declarations}

\bmhead{Funding}
This work was supported by JSPS KAKENHI Grant Number JP24K14846.

\bmhead{Competing interests}
The authors declare no competing interests.

\bmhead{Ethics approval and consent to participate}
Not applicable.

\bmhead{Consent for publication}
Not applicable.

\bmhead{Data availability}
The CIFAR-10 and CIFAR-100 datasets used in the numerical experiments of this study are publicly available and can be obtained from \url{https://www.cs.toronto.edu/~kriz/cifar.html}. The results of the numerical experiments can be reproduced with the code on GitHub (\url{https://github.com/iiduka-researches/sbpg_incr_bs_lr}) and the settings described in its README. Data sets generated during the current study are available from the corresponding author on reasonable request.

\bmhead{Materials availability}
Not applicable.

\bmhead{Code availability}
The code used in the numerical experiments is available at \url{https://github.com/iiduka-researches/sbpg_incr_bs_lr}.

\bmhead{Author contributions}
The first author performed the convergence analysis and the numerical experiments, and wrote the paper. The second author discussed the conception of the study and all aspects of the paper with the first author.

\bmhead{AI Use Declaration}

The authors used Claude to examine the structure and writing of the paper and made all decisions on whether to adopt its outputs. The authors also used ChatGPT to write the programs used in the numerical experiments; see Section~\ref{sec:NumericalExperiments} for details.

\newcounter{mainfigure}
\setcounter{mainfigure}{\value{figure}}
\begin{appendices}
\setcounter{figure}{\value{mainfigure}}
\renewcommand{\thefigure}{\arabic{figure}}

 \section{Derivation of Algorithm \ref{alg:msbpg-l2}}\label{sec:appendix}

 \input{sections/appendix_a}

 \input{sections/appendix_b}

 \end{appendices}

\bibliography{sn-bibliography}

\end{document}

%% file: sections/01_introduction.tex
\subsection{Background}\label{sec:intro_background}
In this paper, we consider the following stochastic optimization problem:
\begin{equation}
\min_{\bm{x} \in \overline{C}} \mathbb{E}_{\bm{\xi}}[f(\bm{x},\bm{\xi})] + R(\bm{x}) \label{eq:DefProblem}
\end{equation}
where $f( \cdot , \bm{\xi})$ is a nonconvex differentiable function on $\overline{C}$, $R$ is a proper lower semicontinuous convex function, $\bm{\xi}$ is a random variable, and $\overline{C}$ is the closure of $C$, which is a nonempty convex open subset of $\mathbb{R}^{d}$. We denote $F(\bm{x}) := \mathbb{E}_{\bm{\xi}}[f(\bm{x},\bm{\xi})]$ and $\Phi (\bm{x} ) := F(\bm{x}) + R(\bm{x}) $.
It is known that problems in machine learning and statistics can be expressed in the form of problem~(\ref{eq:DefProblem}) \cite{Yang2020ProxSGD,JMLR:v21:19-248}.

Stochastic gradient descent (SGD) is known as a basic method for solving optimization problems in machine learning \cite{10.1214/aoms/1177729586}. However, when $R(\bm{x})$ in problem~(\ref{eq:DefProblem}) is nondifferentiable, SGD cannot be applied directly because there are points at which the gradient of $R$ does not exist. The stochastic proximal gradient method is used in such cases \cite{ghadimi_mini-batch_2016}. The convergence analysis of the stochastic proximal gradient method assumes the Lipschitz continuity of the gradient of $F$, but it is known that Lipschitz continuity often fails to hold in machine learning problems \cite{JMLR:v26:23-0657}. With a convexity condition in place of the Lipschitz continuity of the gradient of $F$, Bauschke et al. proposed a proximal gradient method that uses the Bregman distance \cite{BREGMAN1967200} for convex optimization problems \cite{Bauschke2017Descent}. Subsequently, Bolte et al. proposed a proximal gradient method using the Bregman distance for nonconvex optimization problems \cite{doi:10.1137/17M1138558}, and Ding et al. proposed the stochastic Bregman proximal gradient method (SBPG), which extends this method to stochastic optimization problems, and analyzed its convergence \cite{JMLR:v26:23-0657}.

The performance of stochastic optimization algorithms depends on hyperparameters such as the learning rate (LR) and the batch size (BS). Smith et al. showed through numerical experiments that increasing the batch size in SGD can reduce the number of updates \cite{l.2018dont}. In addition, Umeda and Iiduka performed a convergence analysis of SGD with an increasing batch size and theoretically showed the effect of the batch size on convergence \cite{umeda2025increasing}. As for the learning rate, examples of a decaying learning rate include the cosine-annealing learning rate \cite{loshchilov2017sgdr} and the polynomial decay learning rate \cite{7913730}. The linear scaling rule, which sets a large learning rate in proportion to the batch size, has also been proposed \cite{https://doi.org/10.48550/arxiv.1706.02677}. Smith et al. also use an approach that increases the batch size in proportion to the learning rate \cite{l.2018dont}. Furthermore, warm-up, which gradually increases the learning rate at the beginning of training, is used, and Goyal et al. proposed this method to deal with the difficulty in the early stage of training with a large batch size \cite{https://doi.org/10.48550/arxiv.1706.02677}.

\subsection{Motivation}\label{sec:intro_motivation}
Ding et al. analyzed the convergence of SBPG; however, when the batch size is constant, a variance term remains in the upper bound \cite[Theorem 19]{JMLR:v26:23-0657}. In addition, they show the convergence rate for a polynomially increasing batch size with a learning rate that is constant or decreases as an inverse power of the number of steps, but not for an exponentially increasing batch size \cite[Remark 20]{JMLR:v26:23-0657}. Furthermore, they conducted numerical experiments using the cosine-annealing learning rate, but the convergence rate for this learning rate is not shown. The convergence rates for an increasing learning rate and for warm-up are not shown either. Umeda and Iiduka performed convergence analyses with these learning rates and with an increasing batch size, but their analyses are for SGD.

Table~\ref{tab:comparison} compares the results of the previous studies with those of this paper under four schedule types. We obtain convergence rates of SBPG under all four schedule types.

\begin{table}[h]
\caption{Comparison of the convergence rates in the previous studies and in this paper. \checkmark{} indicates that a convergence rate is shown for the schedule type of each column}\label{tab:comparison}
\begin{tabular}{@{}llllll@{}}
\toprule
 & Method & Exponentially & Cosine-annealing & Increasing & Warm-up \\
 & & increasing & and polynomial & LR & \\
 & & BS & decay LRs & & \\
\midrule
Ding et al.~\cite{JMLR:v26:23-0657} & SBPG & $\times$\textsuperscript{a} & $\times$ & $\times$ & $\times$ \\
Umeda and Iiduka~\cite{umeda2025increasing} & SGD & \checkmark & \checkmark & \checkmark & \checkmark \\
This paper & SBPG & \checkmark & \checkmark & \checkmark & \checkmark \\
\botrule
\end{tabular}
\footnotetext{\textsuperscript{a}A convergence rate is shown for a polynomially increasing batch size.}
\end{table}

\subsection{Contributions}\label{sec:intro_contributions}
The contribution of this paper is to show the convergence rates of SBPG under four settings of the batch size and the learning rate. Case 1 (Subsection~\ref{sec:conv_case1}) considers a constant batch size and a decaying learning rate. Theorem~\ref{thm:ConstantBatchSizeandDecayingLearningRate} shows that, with $N$ denoting the number of steps, $B_N$ decreases at the rate $O(1/\sqrt{N})$ for the diminishing learning rate and $O(1/N)$ for the cosine-annealing and polynomial decay learning rates, but a variance term remains in the upper bound (see Theorem~\ref{thm:ConstantBatchSizeandDecayingLearningRate} for $B_N$). Case 2 (Subsection~\ref{sec:conv_case2}) considers an increasing batch size and a decaying learning rate. By Theorem~\ref{thm:Increasingbatchsizeanddecayinglearningrate}, the variance term also approaches $0$ as $N \to \infty$ in this setting, and the expected squared norm of the stochastic Bregman gradient mapping approaches $0$.

Case 3 (Subsection~\ref{sec:conv_case3}) considers increasing both the batch size and the learning rate. Theorem~\ref{thm:IncreasingBatchSizeandLearningRate} shows that, when the batch size and the learning rate are increased exponentially, the expected squared norm of the stochastic Bregman gradient mapping is $O(1/\gamma^{M})$ and approaches $0$ faster than when they are increased polynomially, in which case it is $O(1/M^{1+c_2})$ (see Subsection~\ref{sec:conv_case2} for $M$ and Subsection~\ref{sec:conv_case3} for $\gamma$ and $c_2$). Case 4 (Subsection~\ref{sec:conv_case4}) considers an increasing batch size and a learning rate that is decayed after warm-up. By Theorem~\ref{thm:Warmup}, the upper bound retains a term that is determined by the length of the warm-up and is independent of $N$.

Furthermore, we conducted numerical experiments under the settings of Cases 1--4 using ResNet-18 and CIFAR-100 (Section~\ref{sec:NumericalExperiments}; the results on CIFAR-10 are given in Appendix~\ref{sec:appendix_cifar10}). With the diminishing learning rate, the norm of the stochastic Bregman gradient mapping and the objective function value remained larger than those with the other learning rates. This is consistent with the fact that $B_N$ in Theorem~\ref{thm:ConstantBatchSizeandDecayingLearningRate} and $B_N$ and $V_N$ in Theorem~\ref{thm:Increasingbatchsizeanddecayinglearningrate} are $O(1/\sqrt{N})$ for the diminishing learning rate and $O(1/N)$ for the other learning rates (see Theorem~\ref{thm:Increasingbatchsizeanddecayinglearningrate} for $V_N$). In addition, the objective function value of SBPG decreased to almost the same level as that of SGD, and the test accuracy of SBPG was up to about 1.5 percentage points lower than that of SGD.

%% file: sections/02_Preliminaries.tex
The following notation will be used throughout the paper: $\mathbb{N} := \{0, 1, 2, \ldots\}$ denotes the set of natural numbers including zero; $\mathbb{R}^{d}$ denotes the $d$-dimensional Euclidean space with inner product $\langle \bm{\theta}_{1} , \bm{\theta}_{2} \rangle = \bm{\theta}_{1}^{T} \bm{\theta}_{2}$ for $\bm{\theta}_{1}, \bm{\theta}_{2} \in \mathbb{R}^{d}$ and its induced norm $\| \bm{\theta} \|:= \sqrt{\langle \bm{\theta} , \bm{\theta} \rangle }$; $\overline{C} \subset \mathbb{R}^{d}$ denotes the closure of $C$; $\mathrm{int} \, S$ denotes the set of interior points of $S$; let $F$ be a proper lower semicontinuous function, and define $\mathrm{dom}\, F := \{ \bm{x} \mid F( \bm{x} ) < + \infty \}$; $\tilde{\nabla}_{k}$ denotes an estimator of the gradient $\nabla F ( \bm{x}^{k} )$; $O$ denotes Landau's symbol, that is, $y_{t} = O(x_{t})$ if there exist $c \ge 0$ and $t_{0} \in \mathbb{N}$ such that, for all $t \ge t_{0}$, $y_{t} \le cx_{t}$; $\mathbb{E}[\cdot ]$ denotes the total expectation; $F^{*}$ denotes the Fenchel conjugate function of $F$, that is, $F^{*}(\bm{y}) := \sup \{ \langle \bm{x} , \bm{y} \rangle - F( \bm{x} ) \mid \bm{x} \in \mathbb{R}^{d}\}$ ; define $[n] := \{ 1,2, \ldots , n \}$ and $[0:n] := \{ 0, 1, \ldots , n \}$. A function is of class $\mathcal{C}^{k}(\mathcal{S})$ if it is $k$ times differentiable and the $k$-th derivative is continuous in $\mathcal{S}$. Let $(\Omega , \mathcal{F} , \mathbb{P})$ be a probability space. Let $\{ \bm{\xi}_{k} \}_{ k \ge 0}$ be a stochastic process, and $\{ \mathcal{F}_{k} \}_{k \ge 0}$ be a filtration, where $\mathcal{F}_{k}$ is defined by a $\sigma$-algebra $\mathcal{F}_{k} := \sigma (\bm{\xi}_{0} , \ldots , \bm{\xi}_{k-1})$ on $\Omega$. $\mathbb{E}[\cdot \mid \mathcal{F}_{k}]$ denotes the conditional expectation.

\begin{definition}
Let $f : \mathbb{R}^d \to \overline{\mathbb{R}}$ be a function and 
$\bm{x} \in \mathbb{R}^d$ be a point.
The regular subdifferential of $f$ at $\bm{x}$ is defined as
\begin{equation}
    \hat{\partial} f(\bm{x})
    :=
    \left\{
        \bm{v} \,\middle|\,
        f(\bm{y}) \ge 
        f(\bm{x})
        + \langle \bm{v}, \bm{y} - \bm{x} \rangle
        + o(\|\bm{y} - \bm{x}\|)
    \right\}.
\end{equation}
The limiting subdifferential of $f$ at $\bm{x}$ is defined by
\begin{equation}
    \partial f(\bm{x})
    :=
    \left\{
        \bm{v} \,\middle|\,
        \bm{x}_n \to \bm{x},\ 
        f(\bm{x}_n) \to f(\bm{x}),\ 
        \bm{v}_n \in \hat{\partial} f(\bm{x}_n),
        \text{ and } \bm{v}_n \to \bm{v}
    \right\}.
\end{equation}
\end{definition}

\begin{definition}[Kernel function and Bregman distance]
Let $\mathcal{S} \subset \mathbb{R}^{d}$ be a nonempty, convex and open set.  
A function $\phi : \mathbb{R}^{d} \to (-\infty, +\infty]$ is called a kernel function
associated with $\mathcal{S}$ if it satisfies the following two conditions:
\begin{enumerate}
    \item $\phi$ is proper, lower semicontinuous, and convex, with 
    $\mathrm{dom}\,\phi \subset \overline{\mathcal{S}}$ and 
    $\mathrm{dom}\,\partial \phi = \mathcal{S}$.
    \item $\phi \in \mathcal{C}^{1}(\mathcal{S})$ and 
    $\mathrm{int}\,\mathrm{dom}\,\phi = \mathcal{S}$.
\end{enumerate}
We denote by $\mathcal{M}(\mathcal{S})$ the class of kernel functions
associated with $\mathcal{S}$.  
The Bregman distance \cite{BREGMAN1967200} generated by $\phi$ is the mapping  
$\mathcal{D}_{\phi} : \mathrm{dom}\,\phi \times \mathrm{int}\,\mathrm{dom}\,\phi \to [0,+\infty)$
defined by
\begin{equation}
    \mathcal{D}_{\phi}(\bm{x}, \bm{y})
    = \phi(\bm{x}) - \phi(\bm{y})
    - \langle \nabla \phi(\bm{y}), \bm{x} - \bm{y} \rangle .
\end{equation}
\end{definition}
\begin{definition}[Legendre kernel {\cite[Definition 6]{JMLR:v26:23-0657}}]
Let $\phi : \mathbb{R}^{d} \to (-\infty, +\infty]$ be a proper lower semicontinuous convex function. It is called essentially smooth if $\mathrm{int}\,\mathrm{dom}\,\phi$ is nonempty and $\phi$ is differentiable on $\mathrm{int}\,\mathrm{dom}\,\phi$, and moreover $\lim_{k \to \infty} \| \nabla \phi(\bm{x}^{k}) \| = +\infty$ whenever $\{ \bm{x}^{k} \}_{k \in \mathbb{N}} \subset \mathrm{int}\,\mathrm{dom}\,\phi$ converges to a boundary point of $\mathrm{dom}\,\phi$. The function $\phi$ is called a Legendre function if it is essentially smooth, strictly convex on $\mathrm{int}\,\mathrm{dom}\,\phi$ and supercoercive, i.e., $\lim_{\| \bm{x} \| \to \infty} \phi(\bm{x}) / \| \bm{x} \| = +\infty$. A kernel function $\phi \in \mathcal{M}(\mathcal{S})$ that is a Legendre function is called a Legendre kernel.
\end{definition}

\begin{definition}[{\cite[Lemma 2.1]{doi:10.1137/17M1138558}}]
    Let $\phi \in \mathcal{M}(\mathcal{S})$, and let $f: \mathbb{R}^{d} \to ( - \infty , +\infty ]$ be a proper lower semicontinuous function with $\mathrm{dom}\, f \supset \mathrm{dom}\, \phi$ that is $\mathcal{C}^{1}$ on $\mathcal{S}$. Then $f$ is $L$-smooth adaptable with respect to $\phi$ if and only if for all $\bm{x},\bm{y} \in \mathrm{int} \, \mathrm{dom} \phi$,
    \begin{equation}
        | f(\bm{x}) - f(\bm{y}) - \langle \nabla f (\bm{y}) , \bm{x} - \bm{y} \rangle | \le L \mathcal{D}_{\phi} (\bm{x} , \bm{y}).
    \end{equation}
\end{definition}

\begin{assumption} \label{Asump:Basic}In problem (\ref{eq:DefProblem}),
    \begin{enumerate}
    \item $F$ is a proper lower semicontinuous function with $\mathrm{dom} \, \phi \subset \mathrm{dom} \, F$, and it is $\mathcal{C}^{1}$ on $\mathrm{int} \, C$.
    \item The Legendre kernel $\phi \in \mathcal{M}(C)$ is $\mu$-strongly convex for some $\mu > 0$, and $F$ is $L_{F}$-smooth adaptable with respect to $\phi$.
    \item $R$ is a proper, lower semicontinuous and convex function with $\mathrm{dom} \, R \, \cap \mathrm{int} \, C \neq \emptyset$.
    \item $\inf_{\bm{x} \in \overline{C}} \{ \Phi ( \bm{x} ) \} > - \infty$.
    \end{enumerate}
\end{assumption}

We now introduce the stochastic Bregman proximal gradient method, which will be analyzed in the convergence analysis presented in the next section:
\begin{equation}
    \bm{x}^{k+1} =  \argmin_{\bm{x} \in \overline{C}} \, R(\bm{x}) + \langle \tilde{\nabla}_{k}, \bm{x} - \bm{x}^{k} \rangle + \frac{1}{\alpha_{k}} \mathcal{D}_{\phi}(\bm{x},\bm{x}^{k}) \label{algorithm:SBPG}
\end{equation}
where $\alpha_{k}$ is the learning rate. For the convergence analysis, we impose one additional assumption and introduce two definitions.
\begin{assumption} \label{Asump:noise}
    The estimator satisfies the following two conditions:
    \begin{equation}
        \mathbb{E}[\tilde{\nabla}_{k} \mid \mathcal{F}_{k}] = \nabla F(\bm{x}^{k}) ~~\text{and}~~ \mathbb{E}[\| \tilde{\nabla}_{k} - \nabla F (\bm{x}^{k}) \|^{2} \mid \mathcal{F}_{k}] \le \frac{\sigma^{2}}{b_{k}}
    \end{equation}
    where $b_{k}$ is the batch size in the $k$-th step.
\end{assumption}

\begin{definition}[Bregman proximal mapping]
    Let $C \subset \mathbb{R}^{d}$ be a nonempty convex open set. Let $R$ be a proper lower semicontinuous convex function and $\phi \in \mathcal{M}(C)$ be a Legendre kernel. Then we define the Bregman proximal mapping as
\begin{equation}
\mathrm{prox}_{R}^{\phi} := (\nabla \phi + \partial R)^{-1} \nabla \phi.
\end{equation}
For any $\bm{x} \in \mathrm{int}\,\mathrm{dom}\,\phi$, this is equivalently written as
\begin{equation}
\mathrm{prox}_{R}^{\phi}(\bm{x})
= \argmin_{\bm{u} \in \overline{C}}
\{ R(\bm{u}) + \mathcal{D}_{\phi}(\bm{u}, \bm{x}) \}.
\end{equation}
\end{definition}

\begin{definition}[Stochastic Bregman gradient mapping]
    Let $\alpha > 0$ and $C$ be a nonempty convex open set, and let $\phi \in \mathcal{M}(C)$ be a Legendre kernel. Then, we define the stochastic Bregman gradient mapping associated with (\ref{eq:DefProblem}) by
    \begin{equation}
        \tilde{\mathcal{G}}_{\alpha}(\bm{x}) := \frac{\bm{x} - \mathrm{prox}_{\alpha R}^{\phi} \left( \nabla \phi^{*} \left( \nabla \phi (\bm{x}) - \alpha \tilde{\nabla} \right) \right)}{\alpha}, \label{eq:StochasticBregmanGradientMapping}
    \end{equation}
    where $\tilde{\nabla}$ is an estimator of $\nabla F(\bm{x})$.
\end{definition}

In the following, we state a result that will be useful for the convergence analysis.
\begin{lemma}[{\cite[Theorem 19]{JMLR:v26:23-0657}}] \label{lem:ConvergenceAnalysis}
    Suppose Assumptions \ref{Asump:Basic} and \ref{Asump:noise} hold and $\alpha_{k} < \min \{ 1 , 1 / \mu \} / L_{F}$. Define a random variable $r$ with the distribution $\mathbb{P} \{ r = k \} = \alpha_{k} / \sum_{j=0}^{N-1} \alpha_{j}$ for $k = 0, \ldots, N-1$. Then,
    \begin{equation}
        \mathbb{E} \left[ \left\| \tilde{\mathcal{G}}_{\alpha_{r}}(\bm{x}^{r}) \right\|^{2}\right] \le \frac{2\Delta_{0} + 2 \sum_{k=0}^{N-1} \frac{\alpha_{k}\sigma^{2}}{\mu b_{k}}}{\mu \sum_{k=0}^{N-1} \alpha_{k}},
    \end{equation}
    where $\Delta_{0} := \Phi(\bm{x}^{0}) - \Phi^{*}$ and $\Phi^{*} := \inf_{\bm{x} \in \overline{C}} \Phi(\bm{x})$.
\end{lemma}

%% file: sections/03_0_ConvergenceAnalysis.tex
In this section, based on Lemma~\ref{lem:ConvergenceAnalysis}, we analyze the convergence of Algorithm~(\ref{algorithm:SBPG}) under four settings of the batch size and the learning rate. The four settings are a constant batch size and a decaying learning rate (Subsection~\ref{sec:conv_case1}), an increasing batch size and a decaying learning rate (Subsection~\ref{sec:conv_case2}), an increasing batch size and an increasing learning rate (Subsection~\ref{sec:conv_case3}), and an increasing batch size and a decaying learning rate with warm-up (Subsection~\ref{sec:conv_case4}).

\input{sections/03_1_ConstantBatchSizeDecayingLearningRate}

\input{sections/03_2_IncreasingBatchSizeDecayingLearningRate}

\input{sections/03_3_IncreasingBatchSizeLearningRate}

\input{sections/03_4_Warm-up}

%% file: sections/03_1_ConstantBatchSizeDecayingLearningRate.tex
\subsection{Constant batch size and decaying learning rate}\label{sec:conv_case1}
This subsection focuses on the setting with a constant batch size ${b_{k}}$ and a decaying learning rate $\alpha_{k}$, i.e., for all $ k \in \mathbb{N}$, 
\begin{equation}
    b_{k} = b ~~~\text{and}~~~ \alpha_{k+1} \le \alpha_{k}. \label{eq:DefConstantBatchSizeandDecayingLearningRate}
\end{equation}
Let $p > 0$, $N,E \in \mathbb{N}$. Also, let $\alpha_{\min}$ and $ \alpha_{\max}$ satisfy $0 \le \alpha_{\min} \le \alpha_{\max}$. As examples of the learning rate in (\ref{eq:DefConstantBatchSizeandDecayingLearningRate}), we consider the following, for all $k \in [0:N]$,
\begin{align}
&\text{[Constant LR]}&\alpha_{k} =& \alpha_{\max}, \label{eq:constantLR}\\
&\text{[Diminishing LR]}&\alpha_{k} =& \frac{\alpha_{\max}}{\sqrt{k+1}}, \label{eq:DiminishingLR} \\
&\text{[Cosine-annealing LR]}&\alpha_{k} =& \alpha_{\min} + \frac{\alpha_{\max} - \alpha_{\min}}{2} \left( 1 + \cos \left\lfloor \frac{k}{K} \right\rfloor \frac{\pi}{E} \right), \label{Cosine-annealingLR}\\
&\text{[Polynomial decay LR]}&\alpha_{k} =& (\alpha_{\max} - \alpha_{\min}) \left( 1 - \frac{k}{N} \right)^{p} + \alpha_{\min}\label{PolynomialDecayLR},
\end{align}
where $n$ is the number of training samples, $K=\lceil n / b \rceil$ is the number of steps per epoch, $E$ is the total number of epochs, and the number of steps $N$ in (\ref{PolynomialDecayLR}) is given by $N = KE$. By choosing the learning rates in (\ref{eq:DefConstantBatchSizeandDecayingLearningRate}) according to (\ref{eq:constantLR})–(\ref{PolynomialDecayLR}), we obtain the following convergence result.

\begin{theorem} \label{thm:ConstantBatchSizeandDecayingLearningRate}
Suppose that the conditions in Lemma \ref{lem:ConvergenceAnalysis} hold and that the learning rates satisfy $\alpha_{k} \in [\alpha_{\min}, \alpha_{\max}] \subset [0, \min \{ 1 , 1 / \mu \} / L_{F})$. Then Algorithm (\ref{algorithm:SBPG}), when equipped with the learning rates specified in (\ref{eq:DefConstantBatchSizeandDecayingLearningRate}), guarantees that for any $N \in \mathbb{N}$ with $N \ge 1$,
\begin{equation}
\mathbb{E} \left[ \left\| \tilde{\mathcal{G}}_{\alpha_{r}} (\bm{x}^{r})\right\|^{2} \right] \le \frac{2 \Delta_{0}}{\mu} \underbrace{\frac{1}{\sum_{k=0}^{N-1} \alpha_{k}}}_{B_{N}} + \frac{2 \sigma^{2}}{\mu^{2}b}.
\end{equation}
Moreover, $B_{N}$ satisfies the following bounds:
\begin{equation}
    B_{N} \le 
    \begin{dcases}
        \frac{1}{\alpha_{\max}N} &[\text{Constant LR (\ref{eq:constantLR})}] \\
        \frac{1}{2 \alpha_{\max}(\sqrt{N+1}-1)} &[\text{Diminishing LR (\ref{eq:DiminishingLR})}] \\
        \frac{2}{(\alpha_{\min} + \alpha_{\max})N} &[\text{Cosine-Annealing LR~(\ref{Cosine-annealingLR})}] \\
        \frac{p+1}{(\alpha_{\max}+p\,\alpha_{\min})N} & [\text{Polynomial decay LR (\ref{PolynomialDecayLR})}]
    \end{dcases}.\label{eq:ResultMainTheoremFirst}
\end{equation}
\end{theorem}

\begin{proof}
    From Lemma \ref{lem:ConvergenceAnalysis} and $b_{k} = b$ for all $k \in \mathbb{N}$, we have
    \begin{align}
    \mathbb{E} \left[ \left\| \tilde{\mathcal{G}}_{\alpha_{r}} (\bm{x}^{r})\right\|^{2} \right] \le \frac{2\Delta_{0} + 2 \frac{\sigma^{2}}{\mu b} \sum_{k=0}^{N-1} \alpha_{k} }{\mu \sum_{k=0}^{N-1} \alpha_{k}} = \frac{2 \Delta_{0}}{\mu} \frac{1}{\sum_{k=0}^{N-1} \alpha_{k}} + \frac{2 \sigma^{2}}{\mu^{2}b}.
    \end{align}
    Let $\alpha_{\max} = \alpha$. In the following, we present $B_{N}$ for each learning rate.
    
    \noindent[Constant LR~(\ref{eq:constantLR})] We get
    \begin{equation}
        B_{N} = \frac{1}{\sum_{k=0}^{N-1} \alpha} =\frac{1}{\alpha N}.
    \end{equation}
    \noindent[Diminishing LR~(\ref{eq:DiminishingLR})] We find that
    \begin{equation}
        \sum_{k=0}^{N-1} \frac{1}{\sqrt{k+1}} \ge \int_{0}^{N} \frac{\mathrm{d}k}{\sqrt{k+1}} = 2(\sqrt{N+1}-1).
    \end{equation}
    From this, we deduce that
    \begin{equation}
        B_{N} = \frac{1}{\sum_{k=0}^{N-1} \frac{\alpha}{\sqrt{k+1}}} \le \frac{1}{2 \alpha (\sqrt{N+1}-1)}.
    \end{equation}
    \noindent[Cosine-Annealing LR~(\ref{Cosine-annealingLR})] We obtain
    \begin{equation}
        \sum_{k=0}^{N-1} \alpha_{k} = \alpha_{\min}N + \frac{\alpha_{\max}-\alpha_{\min}}{2}N + \frac{\alpha_{\max} - \alpha_{\min}}{2} \sum_{k=0}^{N-1} \cos \left\lfloor \frac{k}{K} \right\rfloor \frac{\pi}{E}.
    \end{equation}
    Since $\sum_{k=0}^{N} \cos \lfloor k / K \rfloor \pi /E = K - 1$, it follows that
    \begin{equation}
        \sum_{k=0}^{N-1} \cos \left\lfloor \frac{k}{K} \right\rfloor \frac{\pi}{E} = K - 1 - \cos \pi = K.
    \end{equation}
    Hence, from
    \begin{align}
        \sum_{k=0}^{N-1} \alpha_{k} = \alpha_{\min}N + \frac{\alpha_{\max}-\alpha_{\min}}{2}N + \frac{\alpha_{\max} - \alpha_{\min}}{2} K \ge  \frac{(\alpha_{\min} + \alpha_{\max})N}{2},
    \end{align}
    we get
    \begin{equation}
        B_{N} \le \frac{2}{(\alpha_{\min} + \alpha_{\max})N}.
    \end{equation}
    \noindent[Polynomial decay LR~(\ref{PolynomialDecayLR})] Since the function $f(x) = (1 - x)^{p}$ is monotone decreasing on $[0,1)$, we obtain
    \begin{equation}
        \int_{0}^{1} (1 - x)^{p} \mathrm{d}x < \frac{1}{N} \sum_{k=0}^{N-1} \left( 1 - \frac{k}{N} \right)^{p}.
    \end{equation}
    As $\int_{0}^{1} (1 - x)^{p} \mathrm{d}x = 1 / (p+1)$, we get
    \begin{equation}
        \sum_{k=0}^{N-1} \left( 1 - \frac{k}{N} \right)^{p} > \frac{N}{p+1}.
    \end{equation}
    Consequently, from
    \begin{align}
        \sum_{k=0}^{N-1} \alpha_{k} =& (\alpha_{\max} - \alpha_{\min}) \sum_{k=0}^{N-1} \left( 1 - \frac{k}{N} \right)^{p} + \alpha_{\min}N \\
        \ge& (\alpha_{\max} - \alpha_{\min}) \frac{N}{p+1} + \alpha_{\min}N \\
        =& \frac{\alpha_{\max} + \alpha_{\min}p}{p+1}N,
    \end{align}
    we deduce
    \begin{equation}
        B_{N} = \frac{1}{\sum_{k=0}^{N-1} \alpha_{k}} \le \frac{p+1}{(\alpha_{\max} + \alpha_{\min}p)N}.
    \end{equation}
    This completes the proof.
\end{proof}

%% file: sections/03_2_IncreasingBatchSizeDecayingLearningRate.tex
\subsection{Increasing batch size and decaying learning rate}\label{sec:conv_case2}
In this subsection, we study the setting with an increasing batch size $b_{k}$ and a decaying learning rate $\alpha_{k}$, i.e., for all $k \in \mathbb{N}$,
\begin{equation}
    b_{k} \le b_{k+1} ~~ \text{and} ~~ \alpha_{k+1} \le \alpha_{k}. \label{eq:IncreasingBatchSizeandDecayingLearningRate}
\end{equation}
Examples of the batch-size scheme in \eqref{eq:IncreasingBatchSizeandDecayingLearningRate} are given as follows. For all $m \in [0 : M]$ and all 
$k \in S_{m} = \mathbb{N} \cap 
[ \sum_{t=0}^{m-1} K_{t}E_{t} ,\; \sum_{t=0}^{m} K_{t}E_{t})$ (if $m = 0$, we denote  
$S_{0} = \mathbb{N} \cap [0,\, K_{0}E_{0})$),
\begin{align}
    &\text{[Polynomial growth BS]}& b_{k} =&  \left( am \left\lceil \frac{k}{\sum_{t=0}^{m}K_{t}E_{t}} \right\rceil + b_{0}\right)^{c} \label{eq:PolynomialGrowthBS}\\
    &\text{[Exponential growth BS]} & b_{k} =& \delta^{m \left\lceil \frac{k}{\sum_{t=0}^{m}K_{t}E_{t}} \right\rceil}b_{0} \label{eq:ExponentialGrowthBS},
\end{align}
where $M$ is the number of times the batch size is increased, $a > 0$, $c,\delta > 1$. Also, $E_{m}$ and $K_{m}$ are, respectively, the numbers of epochs and steps per epoch when the batch size is $(am + b_{0})^{c}$ or $\delta^{m}b_{0}$. When the learning rate in (\ref{eq:IncreasingBatchSizeandDecayingLearningRate}) is chosen as in (\ref{eq:constantLR})–(\ref{PolynomialDecayLR}) and the batch sizes are set as in (\ref{eq:PolynomialGrowthBS}) and (\ref{eq:ExponentialGrowthBS}), we obtain the following convergence result.
\begin{theorem} \label{thm:Increasingbatchsizeanddecayinglearningrate}
Suppose that the conditions in Lemma \ref{lem:ConvergenceAnalysis} hold and that the learning rates satisfy $\alpha_{k} \in [\alpha_{\min}, \alpha_{\max}] \subset [0, \min \{ 1 , 1 / \mu \} / L_{F})$. Then Algorithm (\ref{algorithm:SBPG}), when equipped with the batch sizes and learning rates specified in (\ref{eq:IncreasingBatchSizeandDecayingLearningRate}), guarantees that for any $M \in \mathbb{N}$ and $N = \sum_{m=0}^{M} K_{m}E_{m}$,
\begin{equation}
    \mathbb{E} \left[ \left\| \tilde{\mathcal{G}}_{\alpha_{r}} (\bm{x}^{r})\right\|^{2} \right] \le \frac{2 \Delta_{0}}{\mu} \underbrace{\frac{1}{\sum_{k=0}^{N-1} \alpha_{k}}}_{B_{N}} + \frac{2\sigma^{2}}{\mu^{2}}\underbrace{\frac{\sum_{k=0}^{N-1}\alpha_{k}b_{k}^{-1}}{\sum_{k=0}^{N-1}\alpha_{k}}}_{V_{N}}
\end{equation}
where the values of $B_{N}$ are given in (\ref{eq:ResultMainTheoremFirst}). For the polynomial growth batch size (\ref{eq:PolynomialGrowthBS}), $V_{N}$ becomes
\begin{equation}
V_{N} \le 
\begin{dcases}
    \frac{l K_{\max} E_{\max}}{ \underline{a}^{c} N} & [\text{Constant LR (\ref{eq:constantLR})}] \\
    \frac{l K_{\max}E_{\max}}{2\underline{a}^{c}(\sqrt{N+1}-1)}&  [\text{Diminishing LR (\ref{eq:DiminishingLR})}] \\
    \frac{2 l \alpha_{\max}  K_{\max}E_{\max}}{\underline{a}^{c}(\alpha_{\max} + \alpha_{\min}) N}& \text{[Cosine-Annealing LR (\ref{Cosine-annealingLR})]} \\
    \frac{l(p+1)\alpha_{\max}K_{\max}E_{\max}}{\underline{a}^{c}(\alpha_{\max}+p\,\alpha_{\min})N}& \text{[Polynomial decay LR (\ref{PolynomialDecayLR})]}
\end{dcases},
\end{equation}
where $l := 2 + 1/(c-1)$ and $\underline{a} := \min \{ a, b_{0} \}$. In addition, for the exponential growth batch size (\ref{eq:ExponentialGrowthBS}), $V_{N}$ becomes
\begin{equation}
V_{N} \le 
\begin{dcases}
    \frac{K_{\max}E_{\max}\delta}{b_{0}(\delta - 1)N} & [\text{Constant LR (\ref{eq:constantLR})}] \\
    \frac{K_{\max}E_{\max} \delta}{2(\sqrt{N+1}-1)b_{0}(\delta -1)} &  [\text{Diminishing LR (\ref{eq:DiminishingLR})}] \\
    \frac{2 \alpha_{\max} K_{\max}E_{\max}\delta}{(\alpha_{\min} + \alpha_{\max})b_{0}(\delta -1)N} & \text{[Cosine-Annealing LR (\ref{Cosine-annealingLR})]} \\
    \frac{(p+1)\alpha_{\max}K_{\max}E_{\max}\delta}{(\alpha_{\max}+p\,\alpha_{\min})b_{0}(\delta - 1) N} & \text{[Polynomial decay LR (\ref{PolynomialDecayLR})]}
\end{dcases}
\end{equation}
where $N = \sum_{m=0}^{M} K_{m}E_{m}$, $E_{\max} = \sup_{M \in \mathbb{N}} \sup_{m \in [0:M]}E_{m} < + \infty$, $K_{\max} = \sup_{M \in \mathbb{N}} \sup_{m \in [0:M]}K_{m} < + \infty$.
\end{theorem}

\begin{proof}
    Let $M \in \mathbb{N}$ and $N = \sum_{m=0}^{M} K_{m}E_{m}$, where $E_{\max} = \sup_{M \in \mathbb{N}} \sup_{m \in [0:M]}E_{m} < + \infty$, $K_{\max} = \sup_{M \in \mathbb{N}} \sup_{m \in [0:M]}K_{m} < + \infty$. We define $S_{0}:= \mathbb{N} \cap [0, K_{0}E_{0})$ and $S_{m} := \mathbb{N} \cap [ \sum_{t=0}^{m-1}K_{t}E_{t}, \sum_{t=0}^{m} K_{t}E_{t})$ for $m \in [M]$. For each batch size, we compute the results for each learning rate.
    
    \noindent[Polynomial growth BS (\ref{eq:PolynomialGrowthBS})] Let $m \in [M]$ and $\alpha_{\max} = \alpha$. We denote $\underline{a} = \min \{ a, b_{0} \}$. As a first step, we compute $\sum_{k=0}^{N-1}b_{k}^{-1}$.
    \begin{align}
    \sum_{k \in S_{m}} \frac{1}{b_{k}} =& \sum_{k \in S_{m}} \frac{1}{\left( am \left\lceil \frac{k}{\sum_{t=0}^{m}K_{t}E_{t}} \right\rceil + b_{0}\right)^{c}} \le \sum_{k \in S_{m}} \frac{1}{ a^{c}m^{c} \left\lceil \frac{k}{\sum_{t=0}^{m}K_{t}E_{t}} \right\rceil^{c} } \\
    \le & \sum_{k \in S_{m}} \frac{1}{a^{c}m^{c}} \le \frac{1}{a^{c}m^{c}} K_{m}E_{m} \le \frac{K_{\max}E_{\max}}{a^{c}} \frac{1}{m^{c}} \le \frac{K_{\max}E_{\max}}{\underline{a}^{c}} \frac{1}{m^{c}}
    \end{align}
    and
    \begin{align}
        \sum_{k \in S_{0}}\frac{1}{b_{k}} = \sum_{k \in S_{0}} \frac{1}{b_{0}^{c}} \le \frac{K_{0}E_{0}}{b_{0}^{c}} \le \frac{K_{\max}E_{\max}}{\underline{a}^{c}}.
    \end{align}
    Therefore, $\sum_{k=0}^{N-1}b^{-1}_{k}$ is given by
    \begin{align}
        \sum_{m=0}^{M}\sum_{k \in S_{m}}\frac{1}{b_{k}} \le &  \frac{K_{\max}E_{\max}}{\underline{a}^{c}} \left( 1 + \sum_{m=1}^{M} \frac{1}{m^{c}} \right) \le \frac{K_{\max}E_{\max}}{\underline{a}^{c}} \left( 1 + \sum_{m=1}^{\infty} \frac{1}{m^{c}} \right) \\
        \le & \frac{K_{\max}E_{\max}}{\underline{a}^{c}} \left( 2 + \int_{1}^{\infty} \frac{1}{x^{c}} \, \mathrm{d}x\right) = \frac{lK_{\max}E_{\max}}{\underline{a}^{c}} \label{eq:LemPolynomialGrowthBSVT}
    \end{align}
    where $l := 2 + 1/(c-1)$. Next, we present the values of $V_{N}$ corresponding to each learning rate.
    
    [Constant LR (\ref{eq:constantLR})]  From (\ref{eq:LemPolynomialGrowthBSVT}), it follows that
    \begin{equation}
        V_{N} = \frac{1}{\sum_{k=0}^{N-1}\alpha} \sum_{k=0}^{N-1} \frac{\alpha}{b_{k}} \le \frac{l K_{\max} E_{\max}}{\underline{a}^{c} N}.
    \end{equation}

    [Diminishing LR (\ref{eq:DiminishingLR})] From (\ref{eq:LemPolynomialGrowthBSVT}), we have that
    \begin{align}
        V_{N} =& \frac{1}{\sum_{k=0}^{N-1} \frac{\alpha}{\sqrt{k+1}}} \sum_{k=0}^{N-1} \frac{\alpha}{b_{k}\sqrt{k+1}} \le \frac{1}{2(\sqrt{N+1}-1)} \sum_{k=0}^{N-1} \frac{1}{b_{k}} \\
        \le & \frac{l K_{\max}E_{\max}}{2\underline{a}^{c}(\sqrt{N+1}-1)}.
    \end{align}

    [Cosine-Annealing LR (\ref{Cosine-annealingLR})] Using the fact that $\cos x \le 1$, we obtain
    \begin{equation}
    \sum_{k=0}^{N-1} \frac{\alpha_{k}}{b_{k}} \le \alpha_{\max} \sum_{k=0}^{N-1} \frac{1}{b_{k}}.
    \end{equation}
    Hence, we get the following result:
    \begin{align}
        V_{N} \le \frac{2 l \alpha_{\max}  K_{\max}E_{\max}}{\underline{a}^{c}(\alpha_{\max} + \alpha_{\min}) N}.
    \end{align}

    [Polynomial decay LR (\ref{PolynomialDecayLR})] Given that $1 - k/N \le 1$, we have
    \begin{equation}
        \sum_{k=0}^{N-1} \frac{\alpha_{k}}{b_{k}} \le \alpha_{\max} \sum_{k=0}^{N-1}\frac{1}{b_{k}}.
    \end{equation}
    As a result, we obtain the following result:
    \begin{align}
        V_{N} \le \frac{l(p+1)\alpha_{\max}K_{\max}E_{\max}}{\underline{a}^{c}(\alpha_{\max}+p\,\alpha_{\min})N}.
    \end{align}

    \noindent[Exponential growth BS (\ref{eq:ExponentialGrowthBS})] Let $\alpha_{\max} = \alpha$. We begin by finding $\sum_{k=0}^{N-1}b_{k}^{-1}$.
    \begin{align}
        \sum_{k \in S_{m}} \frac{1}{b_{k}} = \sum_{k \in S_{m}} \frac{1}{\delta^{m \left\lceil \frac{k}{\sum_{t=0}^{m}K_{t}E_{t}} \right\rceil}b_{0}} \le \sum_{k \in S_{m}} \frac{1}{\delta^{m} b_{0}}\le \frac{K_{\max}E_{\max}}{\delta^{m}b_{0}}. \label{eq:ExponentialgrowthBSlem}
    \end{align}
    From this, it follows that
    \begin{equation}
        \sum_{m=0}^{M}\sum_{k \in S_{m}}\frac{1}{b_{k}} \le \frac{K_{\max}E_{\max}}{b_{0}}\sum_{m=0}^{M}\frac{1}{\delta^{m}} \le \frac{K_{\max}E_{\max} \delta}{b_{0}(\delta - 1)}. \label{eq:ExponentialgrowthBSsum}
    \end{equation}
    We then derive the values of $V_{N}$ for each learning rate.

    [Constant LR (\ref{eq:constantLR})] Using (\ref{eq:ExponentialgrowthBSsum}), we get
    \begin{equation}
        V_{N} = \frac{1}{\sum_{k=0}^{N-1} \alpha} \sum_{k=0}^{N-1} \frac{\alpha}{b_{k}} \le \frac{K_{\max}E_{\max}\delta}{b_{0}(\delta - 1)N}.
    \end{equation}

    [Diminishing LR (\ref{eq:DiminishingLR})] Based on (\ref{eq:ExponentialgrowthBSsum}), we can derive
    \begin{equation}
        V_{N} = \frac{1}{\sum_{k=0}^{N-1}\frac{\alpha}{\sqrt{k+1}}} \sum_{k=0}^{N-1} \frac{\alpha}{\sqrt{k+1}} \frac{1}{b_{k}} \le \frac{K_{\max}E_{\max} \delta}{2(\sqrt{N+1}-1)b_{0}(\delta -1)}.
    \end{equation}

    [Cosine-Annealing LR (\ref{Cosine-annealingLR})] As $\cos x \le 1$, we obtain
    \begin{equation}
        \sum_{k=0}^{N-1}\frac{\alpha_{k}}{b_{k}} \le \alpha_{\max} \sum_{k=0}^{N-1} \frac{1}{b_{k}},
    \end{equation}
    which implies
    \begin{equation}
        V_{N} = \frac{1}{\sum_{k=0}^{N-1}\alpha_{k}} \sum_{k=0}^{N-1} \frac{\alpha_{k}}{b_{k}} \le \frac{2 \alpha_{\max} K_{\max}E_{\max}\delta}{(\alpha_{\min} + \alpha_{\max})b_{0}(\delta -1)N}.
    \end{equation}

    [Polynomial decay LR (\ref{PolynomialDecayLR})] Observing $1 - k / N \le 1$, we have
    \begin{equation}
        \sum_{k=0}^{N-1}\frac{\alpha_{k}}{b_{k}} \le \alpha_{\max} \sum_{k=0}^{N-1} \frac{1}{b_{k}}.
    \end{equation}
    Consequently, the following holds:
    \begin{equation}
        V_{N} = \frac{1}{\sum_{k=0}^{N-1}\alpha_{k}} \sum_{k=0}^{N-1} \frac{\alpha_{k}}{b_{k}} \le \frac{(p+1)\alpha_{\max}K_{\max}E_{\max}\delta}{(\alpha_{\max}+p\,\alpha_{\min})b_{0}(\delta - 1) N}.
    \end{equation}
    Thus, the proof is complete.
\end{proof}

%% file: sections/03_3_IncreasingBatchSizeLearningRate.tex
\subsection{Increasing batch size and learning rate}\label{sec:conv_case3}
In this subsection, we treat the setting with an increasing batch size $b_{k}$ and learning rate $\alpha_{k}$. That is, for $k \in \mathbb{N}$,
\begin{equation}
    b_{k} \le b_{k+1} ~~\text{and}~~ \alpha_{k} \le \alpha_{k+1} . \label{eq:defIncreasingBatchSizeandLearningRate}
\end{equation}
As an example of (\ref{eq:defIncreasingBatchSizeandLearningRate}), we consider the exponential growth learning rate. Specifically,
\begin{equation}
    \alpha_{k} = \gamma^{m \left\lceil \frac{k}{\sum_{t=0}^{m}K_{t}E_{t}}  \right\rceil}\alpha_{0} \label{eq:ExponentialGrowthLearningRate}
\end{equation}
where $\gamma > 1$ satisfies $\gamma < \delta$. In addition, $E_{m}$ and $K_{m}$ are defined as in (\ref{eq:ExponentialGrowthBS}). The exponential growth batch size is also defined in (\ref{eq:ExponentialGrowthBS}). Another example of (\ref{eq:defIncreasingBatchSizeandLearningRate}) is the polynomial growth learning rate, namely,
\begin{equation}
    \alpha_{k} = \left( a_{2} m \left\lceil \frac{k}{\sum_{t=0}^{m}K_{t}E_{t}}  \right\rceil + \alpha_{0} \right)^{c_{2}} \label{eq:PolynomialGrowthLearningRate}
\end{equation}
where $a_{2} > 0$. Moreover, $c_{2} > 0$ satisfies $c_{1} - c_{2} > 1$. Here, $c_{1}$ is the exponent of the polynomial growth batch size used together with (\ref{eq:PolynomialGrowthLearningRate}), namely,
\begin{equation}
    b_{k} = \left( a_{1} m \left\lceil \frac{k}{\sum_{t=0}^{m}K_{t}E_{t}} \right\rceil + b_{0}\right)^{c_{1}} \label{eq:PolynomialGrowthBSLR}
\end{equation}
where $a_{1} > 0$ and $c_{1} > 1$. Using the learning rate in (\ref{eq:defIncreasingBatchSizeandLearningRate}), specified by (\ref{eq:ExponentialGrowthLearningRate}) and (\ref{eq:PolynomialGrowthLearningRate}), together with the batch sizes in (\ref{eq:ExponentialGrowthBS}) and (\ref{eq:PolynomialGrowthBSLR}), we obtain the following convergence result.

\begin{theorem} \label{thm:IncreasingBatchSizeandLearningRate}
Suppose that the conditions in Lemma \ref{lem:ConvergenceAnalysis} hold and that the learning rates satisfy $\alpha_{k} \in [\alpha_{\min}, \alpha_{\max}] \subset [0, \min \{ 1 , 1 / \mu \} / L_{F})$. Then Algorithm (\ref{algorithm:SBPG}), when equipped with the batch sizes and learning rates specified in (\ref{eq:defIncreasingBatchSizeandLearningRate}), guarantees that for any $M \in \mathbb{N}$ with $M \ge 1$ and $N = \sum_{m=0}^{M} K_{m}E_{m}$,
\begin{equation}
    \mathbb{E} \left[ \left\| \tilde{\mathcal{G}}_{\alpha_{r}} (\bm{x}^{r})\right\|^{2} \right] \le \frac{2 \Delta_{0}}{\mu} \underbrace{\frac{1}{\sum_{k=0}^{N-1} \alpha_{k}}}_{B_{N}} + \frac{2\sigma^{2}}{\mu^{2}}\underbrace{\frac{\sum_{k=0}^{N-1}\alpha_{k}b_{k}^{-1}}{\sum_{k=0}^{N-1}\alpha_{k}}}_{V_{N}}.
\end{equation}
For the exponential growth batch size~(\ref{eq:ExponentialGrowthBS}) and learning rate~(\ref{eq:ExponentialGrowthLearningRate}), $B_{N}$ and $V_{N}$ become
\begin{equation}
   B_{N} \le  \frac{\delta}{\alpha_{0}K_{\min}E_{\min} \gamma^{M}}, ~~ V_{N} \le \frac{\delta K_{\max}E_{\max}}{b_{0}(1-\hat{\gamma})\gamma^{M}K_{\min}E_{\min}},
\end{equation}
where $\hat{\gamma} = \gamma / \delta$. $N, K_{\max}, E_{\max}$ are defined as in Theorem \ref{thm:Increasingbatchsizeanddecayinglearningrate}. Also, $E_{\min} = \inf_{M \in \mathbb{N}} \inf_{m \in [0 : M] } E_{m} < + \infty $, $K_{\min} = \inf_{M \in \mathbb{N}} \inf_{m \in [0 : M] } K_{m} < + \infty$. In addition, for the polynomial growth batch size~(\ref{eq:PolynomialGrowthBSLR}) and learning rate~(\ref{eq:PolynomialGrowthLearningRate}), $B_{N}$ and $V_{N}$ become
\begin{equation}
    B_{N} \le \frac{1+c_{2}}{\underline{\alpha}^{c_{2}}K_{\min}E_{\min}M^{1+c_{2}}}, ~~ V_{N} \le  \frac{\overline{\alpha}^{c_{2}}(1+c_{2})qK_{\max}E_{\max}}{\underline{\alpha}^{c_{2}} \underline{b}^{c_{1}}K_{\min}E_{\min}M^{1+c_{2}}},
\end{equation}
where $\underline{\alpha} := \min \{ a_{2}, \alpha_{0} \}$, $\overline{\alpha} := \max \{ a_{2}, \alpha_{0} \}$, $\underline{b} := \min \{ a_{1}, b_{0} \}$, and $q := (c_{1}-c_{2})/(c_{1}-c_{2}-1)$.
\end{theorem}

\begin{proof}
    Let $M \in \mathbb{N}$ and $N = \sum_{m=0}^{M} K_{m}E_{m}$, where $E_{\max} = \sup_{M \in \mathbb{N}} \sup_{m \in [0:M]}E_{m} < + \infty$, $K_{\max} = \sup_{M \in \mathbb{N}} \sup_{m \in [0:M]}K_{m} < + \infty$, $E_{\min} = \inf_{M \in \mathbb{N}} \inf_{m \in [0 : M] } E_{m} < + \infty $, $K_{\min} = \inf_{M \in \mathbb{N}} \inf_{m \in [0 : M] } K_{m} < + \infty$. We define $S_{0}:= \mathbb{N} \cap [0, K_{0}E_{0})$ and $S_{m} := \mathbb{N} \cap [ \sum_{t=0}^{m-1}K_{t}E_{t}, \sum_{t=0}^{m} K_{t}E_{t})$ for $m \in [M]$.

    \noindent[Exponential growth BS~(\ref{eq:ExponentialGrowthBS}) and LR~(\ref{eq:ExponentialGrowthLearningRate})] We obtain
    \begin{align}
        \sum_{m=0}^{M}\sum_{k \in S_{m}} \alpha_{k} =& \sum_{m=0}^{M}\sum_{k \in S_{m}}\gamma^{m \left\lceil \frac{k}{\sum_{t=0}^{m}K_{t}E_{t}}  \right\rceil}\alpha_{0} \ge \alpha_{0} K_{\min}E_{\min} \sum_{m=0}^{M} \gamma^{m} \\
        \ge&\alpha_{0} K_{\min}E_{\min} \gamma^{M} > \frac{\alpha_{0}K_{\min}E_{\min} \gamma^{M}}{\delta}
    \end{align}
    and furthermore,
    \begin{align}
        \sum_{m=0}^{M}\sum_{k \in S_{m}} \frac{\alpha_{k}}{b_{k}} =& \sum_{m=0}^{M}\sum_{k \in S_{m}} \frac{\gamma^{m \left\lceil \frac{k}{\sum_{t=0}^{m}K_{t}E_{t}}  \right\rceil}\alpha_{0}}{\delta^{m \left\lceil \frac{k}{\sum_{t=0}^{m}K_{t}E_{t}}\right\rceil}b_{0}}
        \le K_{\max}E_{\max} \frac{\alpha_{0}}{b_{0}} \sum_{m=0}^{M}\frac{\gamma^{m}}{\delta^{m}}\\
        =& K_{\max}E_{\max} \frac{\alpha_{0}}{b_{0}} \sum_{m=0}^{M}\left( \frac{\gamma}{\delta} \right)^{m}
        \le  K_{\max}E_{\max} \frac{\alpha_{0}}{b_{0}} \frac{1}{1-\hat{\gamma}}
    \end{align}
    where $\hat{\gamma} := \gamma / \delta < 1$. From the results above,
    \begin{equation}
        B_{N} \le \frac{\delta}{\alpha_{0}K_{\min}E_{\min} \gamma^{M}}
    \end{equation}
    and
    \begin{equation}
        V_{N} \le \frac{\delta K_{\max}E_{\max}}{b_{0}(1-\hat{\gamma})\gamma^{M}K_{\min}E_{\min}}.
    \end{equation}

    \noindent[Polynomial growth BS~(\ref{eq:PolynomialGrowthBSLR}) and LR~(\ref{eq:PolynomialGrowthLearningRate})] Let $\underline{\alpha} = \min \{ a_{2}, \alpha_{0} \}$. It follows that
    \begin{align}
        \sum_{k \in S_{m}} \alpha_{k}=& \sum_{k \in S_{m}}\left( a_{2} m \left\lceil \frac{k}{\sum_{t=0}^{m}K_{t}E_{t}}  \right\rceil + \alpha_{0} \right)^{c_{2}} \ge \sum_{k \in S_{m}}(a_{2}m + \alpha_{0})^{c_{2}} \\
        \ge & \underline{\alpha}^{c_{2}} \sum_{k \in S_{m}}(m+1)^{c_{2}} \ge \underline{\alpha}^{c_{2}} K_{\min} E_{\min}(m+1)^{c_{2}}.
    \end{align}
    Therefore,
    \begin{equation}
        \sum_{m=0}^{M}\sum_{k \in S_{m}} \alpha_{k}\ge \underline{\alpha}^{c_{2}} K_{\min} E_{\min} \sum_{m=1}^{M+1}m^{c_{2}} \ge \frac{\underline{\alpha}^{c_{2}} K_{\min} E_{\min}}{1+c_{2}}M^{1+c_{2}}.
    \end{equation}
    Let $\overline{\alpha} = \max \{ a_{2} , \alpha_{0} \}$ and $\underline{b} = \min \{ a_{1} , b_{0} \}$. Then, we also have 
    \begin{align}
        \sum_{m=0}^{M}\sum_{k \in S_{m}} \frac{\alpha_{k}}{b_{k}} 
        \le & K_{\max}E_{\max} \frac{\overline{\alpha}^{c_{2}}}{\underline{b}^{c_{1}}} \sum_{m=0}^{M}\frac{(m+1)^{c_{2}}}{(m+1)^{c_{1}}} 
        \le K_{\max}E_{\max} \frac{\overline{\alpha}^{c_{2}}}{\underline{b}^{c_{1}}} \sum_{m=1}^{M+1} \frac{1}{m^{c_{1}-c_{2}}} \\
        \le & K_{\max}E_{\max} \frac{\overline{\alpha}^{c_{2}}}{\underline{b}^{c_{1}}} \left( 1 + \int_{1}^{+\infty} \frac{1}{x^{c_{1}-c_{2}}} \mathrm{d}x \right) = qK_{\max}E_{\max} \frac{\overline{\alpha}^{c_{2}}}{\underline{b}^{c_{1}}}
    \end{align}
    where $q=(c_{1}-c_{2})/(c_{1}-c_{2}-1)$. From the preceding,
    \begin{equation}
        B_{N} \le \frac{1+c_{2}}{\underline{\alpha}^{c_{2}}K_{\min}E_{\min}M^{1+c_{2}}}
    \end{equation}
    and
    \begin{equation}
        V_{N} \le \frac{\overline{\alpha}^{c_{2}}(1+c_{2})qK_{\max}E_{\max}}{\underline{\alpha}^{c_{2}} \underline{b}^{c_{1}}K_{\min}E_{\min}M^{1+c_{2}}}.
    \end{equation}
    This concludes the proof.
\end{proof}

%% file: sections/03_4_Warm-up.tex
\subsection{Increasing batch size and warm-up decaying learning rate}\label{sec:conv_case4}
In this subsection, we study an increasing batch size and a decaying learning rate with warm-up for given $N_{w}=\sum_{m=0}^{M_{w}-1}K_{m}E_{m}>0$, where $M_{w}$ is the number of times the learning rate is increased during the warm-up:
\begin{equation}
    b_{k} \le b_{k+1} \, (k \in \mathbb{N}) ~~\text{and}~~ \alpha_{k} \le \alpha_{k+1} \, (k \in [0:N_{w}-1]) \land \, \alpha_{k+1} \le \alpha_{k} (k \ge N_{w}). \label{eq:defwarmup}
\end{equation}
Examples of $b_k$ in (\ref{eq:defwarmup}) include the exponential growth batch size~(\ref{eq:ExponentialGrowthBS}) and the polynomial growth batch size~(\ref{eq:PolynomialGrowthBS}). An example of $\alpha_{k}$ in (\ref{eq:defwarmup}) is given by the constant learning rate with warm-up. Specifically, for all $m \in [0:M]$ and all $k \in S_m$,
\begin{equation}
    \alpha_{k} =
    \begin{dcases}
        \gamma ^{m \left\lceil \frac{k}{\sum_{t=0}^{m}K_{t}E_{t}} \right\rceil} \alpha_{0} & (m \in [0:M_{w}-1]) \\
        \gamma^{M_{w}} \alpha_{0} &(m \in [M_{w}:M])
    \end{dcases}. \label{eq:ConstantLRWarmup}
\end{equation}
Similarly, another example is the cosine-annealing learning rate with warm-up,
given by
\begin{equation}
    \alpha_{k} = 
    \begin{dcases}
        \gamma ^{m \left\lceil \frac{k}{\sum_{t=0}^{m}K_{t}E_{t}} \right\rceil} \alpha_{0} &  (m \in [0:M_{w}-1]) \\
        \alpha_{\min} + \frac{\alpha_{\max} - \alpha_{\min}}{2} & \\
        \times \left\{ 1 + \cos \left( \sum_{t=0}^{m-1}E_{t} + \left\lfloor \frac{k - \sum_{t=0}^{m-1}K_{t}E_{t}}{K_{m}} \right\rfloor - E_{w}\right) \frac{\pi}{E_{\mathrm{tot}} - E_{w}}\right\} &(m\in [M_{w}:M])
    \end{dcases} \label{eq:CosineLRWarmup}
\end{equation}
where $E_{\mathrm{tot}} := \sum_{t=0}^{M}E_{t}$ is the total number of epochs, $E_{w} := \sum_{t=0}^{M_{w}-1}E_{t}$ is the number of warm-up epochs, $\alpha_{\min} \ge 0$, $\alpha_{\max}=\gamma^{M_{w}}\alpha_{0}$, and $\gamma$ is defined as in (\ref{eq:ExponentialGrowthLearningRate}). Under the settings described above, the following results are obtained.

\begin{theorem} \label{thm:Warmup}
    Suppose that the conditions in Lemma \ref{lem:ConvergenceAnalysis} hold and that the learning rates satisfy $\alpha_{k} \in [\alpha_{\min}, \alpha_{\max}] \subset [0, \min \{ 1 , 1 / \mu \} / L_{F})$. Then Algorithm (\ref{algorithm:SBPG}), when equipped with the batch sizes and learning rates specified in (\ref{eq:defwarmup}), guarantees that for any $M \in \mathbb{N}$ with $M \ge M_{w}$ and $N = \sum_{m=0}^{M} K_{m}E_{m}$,
\begin{equation}
    \mathbb{E} \left[ \left\| \tilde{\mathcal{G}}_{\alpha_{r}} (\bm{x}^{r})\right\|^{2} \right] \le \frac{2 \Delta_{0}}{\mu} \underbrace{\frac{1}{\sum_{k=0}^{N-1} \alpha_{k}}}_{B_{N}} + \frac{2\sigma^{2}}{\mu^{2}}\underbrace{\frac{\sum_{k=0}^{N-1}\alpha_{k}b_{k}^{-1}}{\sum_{k=0}^{N-1}\alpha_{k}}}_{V_{N}},
\end{equation}
where $b_{k}$ is the exponential growth batch size defined by (\ref{eq:ExponentialGrowthBS}) with $\delta, \gamma >1$ such that $\gamma < \delta$. Moreover, the quantities $B_{N}$ and $V_{N}$ are given in
\begin{align}
    B_{N} \le & 
    \begin{dcases}
        \frac{\delta}{\alpha_{0}K_{\min}E_{\min} \gamma^{M_{w}}} + \frac{1}{\alpha_{\max}(N-N_{w})}& \text{[Constant LR (\ref{eq:ConstantLRWarmup})]}\\
        \frac{\delta}{\alpha_{0}K_{\min}E_{\min} \gamma^{M_{w}}} + \frac{2}{(\alpha_{\min} + \alpha_{\max})(N - N_{w})}& \text{[Cosine-Annealing LR (\ref{eq:CosineLRWarmup})]}
    \end{dcases} \\
    V_{N} \le &
    \begin{dcases}
        \frac{\delta K_{\max}E_{\max}}{b_{0}(1-\hat{\gamma})\gamma^{M_{w}}K_{\min}E_{\min}} + \frac{K_{\max}E_{\max}\delta}{b_{0}(\delta - 1)(N - N_{w})}& \text{[Constant LR (\ref{eq:ConstantLRWarmup})]}\\
        \frac{\delta K_{\max}E_{\max}}{b_{0}(1-\hat{\gamma})\gamma^{M_{w}}K_{\min}E_{\min}} + \frac{2 \alpha_{\max} K_{\max}E_{\max}\delta}{(\alpha_{\min} + \alpha_{\max})b_{0}(\delta -1)(N-N_{w})}& \text{[Cosine-Annealing LR (\ref{eq:CosineLRWarmup})]}
    \end{dcases}
\end{align}
where $K_{\min}, K_{\max}, E_{\min}, E_{\max}$ are defined as in Theorem \ref{thm:Increasingbatchsizeanddecayinglearningrate} and Theorem \ref{thm:IncreasingBatchSizeandLearningRate}.
\end{theorem}

\begin{proof}
    The first inequality follows from Lemma \ref{lem:ConvergenceAnalysis}. Let $A_{w} := \sum_{k=0}^{N_{w}-1}\alpha_{k}$ and $A_{d} := \sum_{k=N_{w}}^{N-1}\alpha_{k}$.
    The computations in the proof of Theorem \ref{thm:IncreasingBatchSizeandLearningRate} with $M$ replaced by $M_{w}-1$, together with $\gamma < \delta$, give
    \begin{equation}
        A_{w} \ge \alpha_{0}K_{\min}E_{\min}\gamma^{M_{w}-1} > \frac{\alpha_{0}K_{\min}E_{\min}\gamma^{M_{w}}}{\delta}
        ~~\text{and}~~
        \sum_{k=0}^{N_{w}-1}\frac{\alpha_{k}}{b_{k}} \le \frac{K_{\max}E_{\max}\alpha_{0}}{b_{0}(1-\hat{\gamma})}.
    \end{equation}
    For $k \ge N_{w}$, the learning rate (\ref{eq:ConstantLRWarmup}) is the constant $\alpha_{\max}$, and (\ref{eq:CosineLRWarmup}) is the cosine-annealing learning rate over the remaining $N - N_{w}$ steps. Hence, as in the proof of (\ref{eq:ResultMainTheoremFirst}), we have $A_{d} = \alpha_{\max}(N-N_{w})$ for (\ref{eq:ConstantLRWarmup}) and $A_{d} \ge (\alpha_{\min}+\alpha_{\max})(N-N_{w})/2$ for (\ref{eq:CosineLRWarmup}). Moreover, from $\alpha_{k} \le \alpha_{\max}$ and (\ref{eq:ExponentialgrowthBSsum}),
    \begin{equation}
        \sum_{k=N_{w}}^{N-1}\frac{\alpha_{k}}{b_{k}} \le \alpha_{\max}\sum_{k=0}^{N-1}\frac{1}{b_{k}} \le \frac{\alpha_{\max}K_{\max}E_{\max}\delta}{b_{0}(\delta-1)}.
    \end{equation}
    The claim follows from these bounds, together with $B_{N} = 1/(A_{w}+A_{d}) \le 1/A_{w} + 1/A_{d}$ and
    $V_{N} \le \frac{1}{A_{w}}\sum_{k=0}^{N_{w}-1}\frac{\alpha_{k}}{b_{k}} + \frac{1}{A_{d}}\sum_{k=N_{w}}^{N-1}\frac{\alpha_{k}}{b_{k}}$.
\end{proof}

%% file: sections/04_0_NumericalExperiments.tex
To assess the performance of SBPG, we consider its application to the problem of training a deep neural network.
The problem is formulated as follows:
\begin{equation}
    \min_{\bm{W}} \underbrace{\frac{1}{n} \sum_{j=1}^{n} \mathcal{L}(\mathcal{DNN}(\bm{W},\bm{x}_{j}),y_{j})}_{F(\bm{W})} + \underbrace{\lambda \| \bm{W} \|^{2}}_{R(\bm{W})} \label{eq:OptimizationProblemForDeepNural}
\end{equation}
where $\mathcal{DNN}(\bm{W}, \bm{x})$ denotes the neural network function with training parameters $\bm{W}$ and input data $\bm{x}$, and $\mathcal{L}$ is the loss function that measures the discrepancy between the network output $\mathcal{DNN}(\bm{W}, \bm{x}_{j})$ and the label $y_{j}$. $\lambda \| \bm{W} \|^{2}$ denotes the regularization term.
In our numerical experiments, we set $\lambda = 1 \times 10^{-3}$ in problem~(\ref{eq:OptimizationProblemForDeepNural}).
This is to use the same setting as in the previous study \cite[Subsection 5.2]{JMLR:v26:23-0657}.
For problem~(\ref{eq:OptimizationProblemForDeepNural}), it is difficult to compute $L_F$ exactly, so there is no guarantee that the learning rates we used satisfy the conditions on the learning rate in the theorems of Section~\ref{ConvergenceAnalysis}.
A similar discussion can be found, for example, in \cite[Subsection 4.1]{Kawamoto2026}.

\begin{algorithm}[H]
\caption{SBPG with $L_2$ regularization}
\label{alg:msbpg-l2}
\begin{algorithmic}[1]
\State \textbf{Input:} Total number of steps $N$, learning rate $\alpha_k$, regularization parameter $\lambda$, $\kappa$ and $r$ to determine the kernel function $\phi$.
\State \textbf{Initialize:} Set $\bm{W}=\bm{W}^0$
\For{$k=0,\ldots,N-1$}
    \State Calculate mini-batch gradient $\tilde{\nabla}_k$ at $\bm{W}^{k}$;
    \For{$i=1,\ldots,L$}
        \State $\bm{p}_i^k=\alpha_k \tilde{\nabla}_{k,i}-\nabla\phi_i(\bm{W}_i^{k})$;
        \State Solve $\kappa \| \bm{p}_i^{k} \|^{r-2} t^{r-1}_{i} + (2 \alpha_{k} \lambda + 1)t_{i} - 1=0$ to get $t_i^k$;
        \State $\bm{W}_i^{k+1}=-t_i^k \bm{p}_i^k$;
    \EndFor
\EndFor
\State \textbf{Output:} $\bm{W}^1,\ldots,\bm{W}^N$.
\end{algorithmic}
\end{algorithm}

The SBPG algorithm for problem~(\ref{eq:OptimizationProblemForDeepNural}) is presented in Algorithm \ref{alg:msbpg-l2}.
The derivation of Algorithm \ref{alg:msbpg-l2} is provided in Appendix \ref{sec:appendix_Derivation_Algorithm}.
We set the parameters of the SBPG algorithm to $\kappa = 1 \times 10^{-2}$ and $r = 4$, the same values as in the previous study \cite[Subsection 5.2]{JMLR:v26:23-0657}.
We compute $t_{i}^{*}$ in (\ref{eq:subproblem_solution}) by Newton's method.

 We conducted experiments by training ResNet-18~\cite{7780459} on the CIFAR-100 dataset~\cite{Krizhevsky2009LearningML}; the results on CIFAR-10 are given in Appendix \ref{sec:appendix_cifar10}.
For training, we used standard data augmentation, namely random cropping and horizontal flipping.
Each experiment was run for 300 epochs and repeated three times, with seeds 0, 1, and 2.
Accordingly, in the figures of the experimental results, the solid line shows the mean over the three runs and the band shows the range from the minimum to the maximum.
In addition, in the figures of the test accuracy, when the differences between the results are not visible, we show an enlarged view of the range from epoch 280 to epoch 300.

\paragraph{Settings of the Cases and evaluation method}
In our numerical experiments, we considered four ways of changing the learning rate and the batch size, which we refer to as Cases 1--4.
Their overview is given in Table~\ref{tab:cases}.
The details of the settings of the learning rate and the batch size are explained in each subsection.

\begin{table}[h]
\caption{Settings of the batch size and the learning rate in each Case and the corresponding theorems}\label{tab:cases}
\begin{tabular}{@{}llll@{}}
\toprule
Case & Theorem & Batch size & Learning rate \\
\midrule
1 & \ref{thm:ConstantBatchSizeandDecayingLearningRate} & Constant & Decaying \\
2 & \ref{thm:Increasingbatchsizeanddecayinglearningrate} & Increasing & Decaying \\
3 & \ref{thm:IncreasingBatchSizeandLearningRate} & Increasing & Increasing \\
4 & \ref{thm:Warmup} & Increasing & Warm-up \\
\botrule
\end{tabular}
\end{table}

In each Case, we compared the test accuracy, the objective function value, and the norm of the stochastic Bregman gradient mapping across the settings.
Here, the objective function value is that of problem~(\ref{eq:OptimizationProblemForDeepNural}), and it is computed on the training data without data augmentation.
The norm of the stochastic Bregman gradient mapping is computed as $\| (\bm{W}^{k} - \bm{W}^{k+1}) / \alpha_k \|$, which corresponds to the norm of $\tilde{\mathcal{G}}_{\alpha_k}(\bm{W}^{k})$ in (\ref{eq:StochasticBregmanGradientMapping}).
Hereafter, we denote this norm by gnorm.
Of the three quantities, the test accuracy and the objective function value are computed at the end of each epoch.
For gnorm, the values computed at each step are averaged over one epoch and then over the three runs, and the figures show the minimum of this average from the first epoch up to each epoch.

\paragraph{Comparison with SGD and Adam}
In each Case, we compared the experimental results of SBPG with those of SGD and Adam.
The quantities compared are the objective function value and the test accuracy.
For SBPG, in each Case, we averaged the test accuracy at epoch 300 over the three runs and chose the setting with the highest average.
We refer to this setting as the best SBPG.
For SGD and Adam, we ran the settings of each Case with seed 0 only and chose, among them, the one with the highest test accuracy at epoch 300.
For the settings chosen for SGD and Adam, we also ran the experiments with seeds 1 and 2.
For SGD, we set the momentum to 0, and for Adam, we set $\beta = (0.9, 0.999)$.
In addition, for both SGD and Adam, we do not use weight decay but add $\lambda \| \bm{W} \|^{2}$ ($\lambda = 1 \times 10^{-3}$) to the loss.
We used the same candidates for the learning rate for SBPG, SGD, and Adam.

\paragraph{Computing and software environments}
The computing environment was an Intel Xeon Silver 4316 (2.30GHz) and one NVIDIA A100 80GB PCIe.
The software environment was Python 3.11.13, PyTorch 2.5.1, and CUDA 12.4.
We used matplotlib in Python to plot the results.
The code used in our experiments is available at \url{https://github.com/iiduka-researches/sbpg_incr_bs_lr}.

\paragraph{AI assistance}
We used ChatGPT to write the implementation of SBPG and the code for drawing the figures.
We then tested the generated code and verified that it worked as intended.

\input{sections/04_1_ConstantBatchSizeDecayingLearningRate}

\input{sections/04_2_IncreasingBatchSizeDecayingLearningRate}

\input{sections/04_3_IncreasingBatchSizeLearningRate}

\input{sections/04_4_Warm-up}

%% file: sections/04_1_ConstantBatchSizeDecayingLearningRate.tex
\subsection{Case 1: Constant batch size and decaying learning rate}\label{sec:exp_case1}
In this subsection, we present the results obtained with a constant batch size and a decaying learning rate.
This setting is Case 1 and corresponds to Theorem~\ref{thm:ConstantBatchSizeandDecayingLearningRate}.

The batch size is fixed at $b = 2^{7} = 128$.
We use the learning rates (\ref{eq:constantLR})--(\ref{PolynomialDecayLR}).
The initial learning rate is $\alpha_0 = \alpha_{\max} = 0.1$, the same value as in \cite[Subsection 5.2]{JMLR:v26:23-0657}.
In addition, $\alpha_{\min} = 0$, and the exponent in (\ref{PolynomialDecayLR}) is $p = 2$.
The diminishing and polynomial decay learning rates were updated at every step, and the cosine-annealing learning rate was updated at every epoch.
These settings of the batch size and the learning rate are the same as those in \cite[Section 4]{umeda2025increasing}.

\begin{figure}[H]
\centering
\begin{minipage}[t]{0.49\textwidth}
\centering
\includegraphics{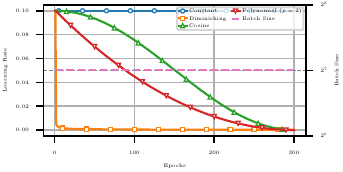}\par
(a) Learning rate and batch size
\end{minipage}
\hfill
\begin{minipage}[t]{0.49\textwidth}
\centering
\includegraphics{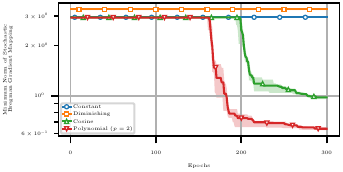}\par
(b) Minimum norm of stochastic Bregman gradient mapping
\end{minipage}

\medskip
\begin{minipage}[t]{0.49\textwidth}
\centering
\includegraphics{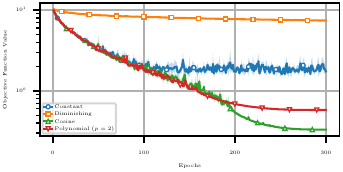}\par
(c) Objective function value
\end{minipage}
\hfill
\begin{minipage}[t]{0.49\textwidth}
\centering
\includegraphics{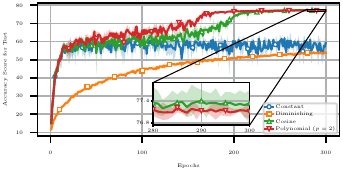}\par
(d) Test accuracy
\end{minipage}
\caption{CIFAR-100, Case~1: SBPG with all learning rate schedules. For how to read the solid lines, bands, and enlarged views, see the beginning of Section~\ref{sec:NumericalExperiments}}
\label{fig:cifar100_case1_sbpg}
\end{figure}

Fig.~\ref{fig:cifar100_case1_sbpg} shows the results for Case 1.
With the diminishing learning rate, gnorm and the objective function value hardly decreased, because the learning rate falls to almost 0 within the first epoch.
This is consistent with Theorem~\ref{thm:ConstantBatchSizeandDecayingLearningRate}, in which the upper bound on $B_N$ for the diminishing learning rate is $O(1/\sqrt{N})$ and decreases more slowly than the $O(1/N)$ bounds for the other learning rates.

\begin{figure}[H]
\centering
\begin{minipage}[t]{0.49\textwidth}
\centering
\includegraphics{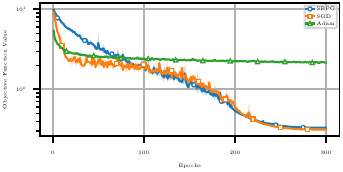}\par
(a) Objective function value
\end{minipage}
\hfill
\begin{minipage}[t]{0.49\textwidth}
\centering
\includegraphics{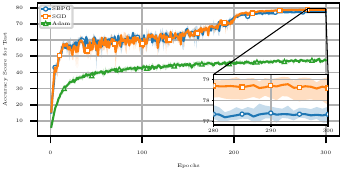}\par
(b) Test accuracy
\end{minipage}
\caption{CIFAR-100, Case~1: comparison of the best SBPG with SGD and Adam. For how to read the solid lines, bands, and enlarged views, see the beginning of Section~\ref{sec:NumericalExperiments}}
\label{fig:cifar100_case1_comparison}
\end{figure}

Fig.~\ref{fig:cifar100_case1_comparison} shows the results of the best SBPG, SGD, and Adam in Case 1.
The best SBPG was the setting with the cosine-annealing learning rate.
The objective function value of SBPG decreased to the same level as that of SGD, and the final test accuracy of SBPG was about 1.5 percentage points lower than that of SGD.

%% file: sections/04_2_IncreasingBatchSizeDecayingLearningRate.tex
\subsection{Case 2: Increasing batch size and decaying learning rate}\label{sec:exp_case2}
In this subsection, we present the results obtained with an increasing batch size and a decaying learning rate.
This setting is Case 2 and corresponds to Theorem~\ref{thm:Increasingbatchsizeanddecayinglearningrate}.

The batch size is increased exponentially as in (\ref{eq:ExponentialGrowthBS}) with $b_0 = 2^{3} = 8$ and $\delta = 2$, and is doubled every 30 epochs.
In the last 30 epochs, the batch size is 4096.
This setting is the same as that in \cite[Section 4]{umeda2025increasing}.
For the learning rate, we used the same four schedules as in Subsection~\ref{sec:exp_case1}, with the same settings.

\begin{figure}[H]
\centering
\begin{minipage}[t]{0.49\textwidth}
\centering
\includegraphics{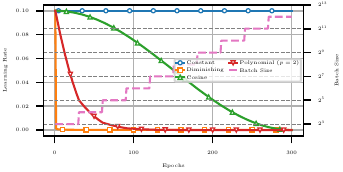}\par
(a) Learning rate and batch size
\end{minipage}
\hfill
\begin{minipage}[t]{0.49\textwidth}
\centering
\includegraphics{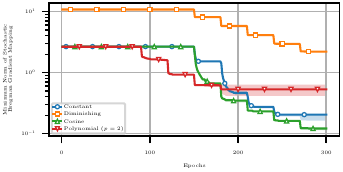}\par
(b) Minimum norm of stochastic Bregman gradient mapping
\end{minipage}

\medskip
\begin{minipage}[t]{0.49\textwidth}
\centering
\includegraphics{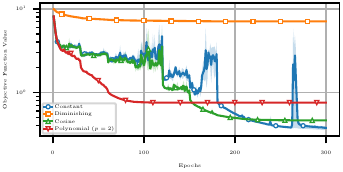}\par
(c) Objective function value
\end{minipage}
\hfill
\begin{minipage}[t]{0.49\textwidth}
\centering
\includegraphics{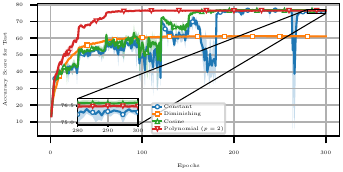}\par
(d) Test accuracy
\end{minipage}
\caption{CIFAR-100, Case~2: SBPG with all learning rate schedules. For how to read the solid lines, bands, and enlarged views, see the beginning of Section~\ref{sec:NumericalExperiments}}
\label{fig:cifar100_case2_sbpg}
\end{figure}

Fig.~\ref{fig:cifar100_case2_sbpg} shows the results for Case 2.
With the constant learning rate, gnorm decreased in steps each time the batch size was increased.
With the diminishing learning rate, gnorm and the objective function value were the largest, because the learning rate falls to almost 0 within the first epoch.
This is consistent with Theorem~\ref{thm:Increasingbatchsizeanddecayinglearningrate}, in which the upper bounds on $B_N$ and $V_N$ for the diminishing learning rate are $O(1/\sqrt{N})$ and decrease more slowly than those for the other learning rates.
Since the polynomial decay learning rate is updated at every step, it fell to almost 0 in the first few tens of epochs, where the batch size is small and the number of steps is large; after that, gnorm and the objective function value hardly decreased.

\begin{figure}[H]
\centering
\begin{minipage}[t]{0.49\textwidth}
\centering
\includegraphics{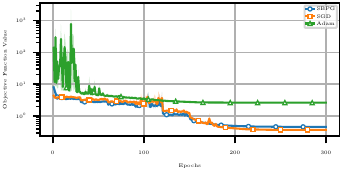}\par
(a) Objective function value
\end{minipage}
\hfill
\begin{minipage}[t]{0.49\textwidth}
\centering
\includegraphics{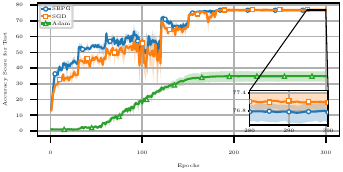}\par
(b) Test accuracy
\end{minipage}
\caption{CIFAR-100, Case~2: comparison of the best SBPG with SGD and Adam. For how to read the solid lines, bands, and enlarged views, see the beginning of Section~\ref{sec:NumericalExperiments}}
\label{fig:cifar100_case2_comparison}
\end{figure}

Fig.~\ref{fig:cifar100_case2_comparison} shows the results of the best SBPG, SGD, and Adam in Case 2.
The best SBPG was the setting with the cosine-annealing learning rate.
The objective function value of SBPG decreased to almost the same level as that of SGD, and the final test accuracy of SBPG was about 0.5 percentage points lower than that of SGD.

%% file: sections/04_3_IncreasingBatchSizeLearningRate.tex
\subsection{Case 3: Increasing batch size and learning rate}\label{sec:exp_case3}
In this subsection, we present the results obtained when both the batch size and the learning rate are increased.
This setting is Case 3 and corresponds to Theorem~\ref{thm:IncreasingBatchSizeandLearningRate}.

The setting of the batch size is the same as in Subsection~\ref{sec:exp_case2}.
The learning rate is increased exponentially as in (\ref{eq:ExponentialGrowthLearningRate}) with $\alpha_0 = 0.01$, and is multiplied by $\gamma$ every 30 epochs, where
\begin{equation}
\gamma = \left( \frac{\alpha_{\max}}{\alpha_0} \right)^{1/M}
\end{equation}
and $M = 9$ in our experiments.
The schedule of increasing the learning rate and the batch size every 30 epochs is the same as that in \cite[Section 4]{umeda2025increasing}.
We used $\alpha_{\max} = 0.05, 0.062, 0.073$.
These values were chosen by a grid search over $\alpha_{\max}$ from 0.05 to 0.1 in steps of 0.001 because they gave high test accuracy at epoch 300.
For these values of $\alpha_{\max}$, $\gamma$ is approximately 1.196, 1.225, and 1.247, respectively, all of which satisfy the condition $\gamma < \delta = 2$ of Theorem~\ref{thm:IncreasingBatchSizeandLearningRate}.
In addition, increasing the learning rate and the batch size at the same interval also agrees with the setting of Theorem~\ref{thm:IncreasingBatchSizeandLearningRate}.

\begin{figure}[H]
\centering
\begin{minipage}[t]{0.49\textwidth}
\centering
\includegraphics{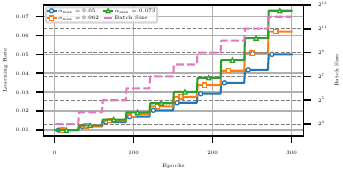}\par
(a) Learning rate and batch size
\end{minipage}
\hfill
\begin{minipage}[t]{0.49\textwidth}
\centering
\includegraphics{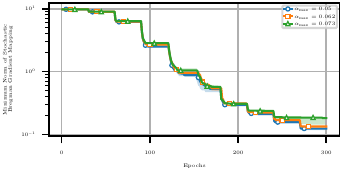}\par
(b) Minimum norm of stochastic Bregman gradient mapping
\end{minipage}

\medskip
\begin{minipage}[t]{0.49\textwidth}
\centering
\includegraphics{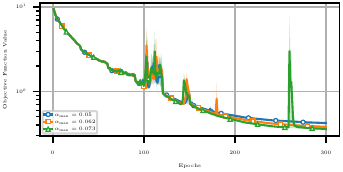}\par
(c) Objective function value
\end{minipage}
\hfill
\begin{minipage}[t]{0.49\textwidth}
\centering
\includegraphics{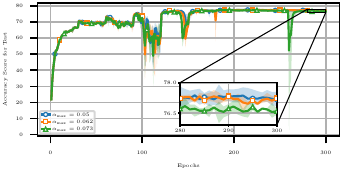}\par
(d) Test accuracy
\end{minipage}
\caption{CIFAR-100, Case~3: SBPG with the three values of $\alpha_{\max}$. For how to read the solid lines, bands, and enlarged views, see the beginning of Section~\ref{sec:NumericalExperiments}}
\label{fig:cifar100_case3_sbpg}
\end{figure}

Fig.~\ref{fig:cifar100_case3_sbpg} shows the results for Case 3.
The differences in gnorm, the objective function value, and the test accuracy among the three values of $\alpha_{\max}$ were small.

\begin{figure}[H]
\centering
\begin{minipage}[t]{0.49\textwidth}
\centering
\includegraphics{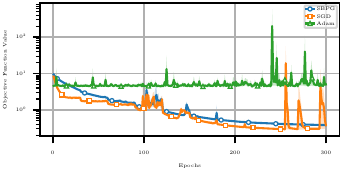}\par
(a) Objective function value
\end{minipage}
\hfill
\begin{minipage}[t]{0.49\textwidth}
\centering
\includegraphics{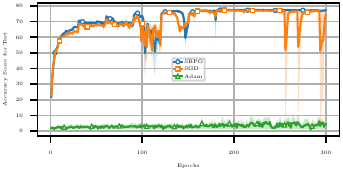}\par
(b) Test accuracy
\end{minipage}
\caption{CIFAR-100, Case~3: comparison of the best SBPG with SGD and Adam. For how to read the solid lines, bands, and enlarged views, see the beginning of Section~\ref{sec:NumericalExperiments}}
\label{fig:cifar100_case3_comparison}
\end{figure}

Fig.~\ref{fig:cifar100_case3_comparison} shows the results of the best SBPG, SGD, and Adam in Case 3.
The best SBPG was the setting with $\alpha_{\max} = 0.062$.
The objective function value and the test accuracy of SBPG at epoch 300 were almost the same as those of SGD, but the values of SBPG at each epoch were more stable than those of SGD.

%% file: sections/04_4_Warm-up.tex
\subsection{Case 4: Increasing batch size and warm-up decaying learning rate}\label{sec:exp_case4}
In this subsection, we present the results obtained when the batch size is increased and warm-up is applied to the learning rate.
This setting is Case 4 and corresponds to Theorem~\ref{thm:Warmup}.

The setting of the batch size is the same as in Subsection~\ref{sec:exp_case2}.
During the first 30 epochs, the learning rate is multiplied by $\gamma$ every 3 epochs; after that, the constant (\ref{eq:ConstantLRWarmup}) or cosine-annealing (\ref{eq:CosineLRWarmup}) learning rate is used.
Here, $\alpha_0$, $\alpha_{\max}$, and $\gamma$ take the same values as in Subsection~\ref{sec:exp_case3}, and $\alpha_{\min} = 0$.
The three values of $\alpha_{\max}$ and the two learning rates give six settings.

The settings of the numerical experiments in this subsection are the same as those in \cite[Section 4]{umeda2025increasing}, but they do not agree with the setting of Theorem~\ref{thm:Warmup}.
Theorem~\ref{thm:Warmup} assumes that the learning rate is increased at the same interval as the batch size, whereas in our experiments, during warm-up, the learning rate is updated every 3 epochs and the batch size every 30 epochs.
We used this setting so that our results can be compared with the experiments of the previous study, and a similar point is also discussed in \cite[Section 4]{kondo2026accelerating}.

\begin{figure}[H]
\centering
\begin{minipage}[t]{0.49\textwidth}
\centering
\includegraphics{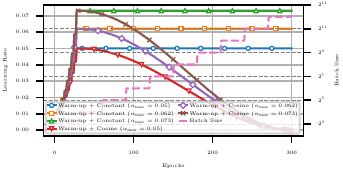}\par
(a) Learning rate and batch size
\end{minipage}
\hfill
\begin{minipage}[t]{0.49\textwidth}
\centering
\includegraphics{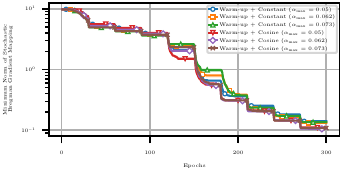}\par
(b) Minimum norm of stochastic Bregman gradient mapping
\end{minipage}

\medskip
\begin{minipage}[t]{0.49\textwidth}
\centering
\includegraphics{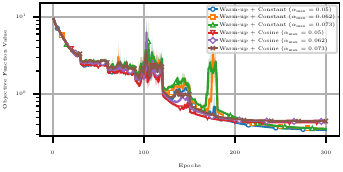}\par
(c) Objective function value
\end{minipage}
\hfill
\begin{minipage}[t]{0.49\textwidth}
\centering
\includegraphics{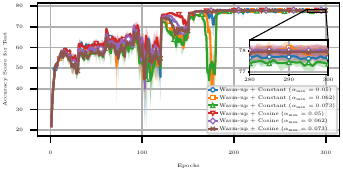}\par
(d) Test accuracy
\end{minipage}
\caption{CIFAR-100, Case~4: SBPG with all learning rate schedules. For how to read the solid lines, bands, and enlarged views, see the beginning of Section~\ref{sec:NumericalExperiments}}
\label{fig:cifar100_case4_sbpg}
\end{figure}

Fig.~\ref{fig:cifar100_case4_sbpg} shows the results for Case 4.
In all six settings, gnorm decreased in steps each time the batch size was increased.
In addition, the differences in gnorm, the objective function value, and the test accuracy among the six settings were small.

\begin{figure}[H]
\centering
\begin{minipage}[t]{0.49\textwidth}
\centering
\includegraphics{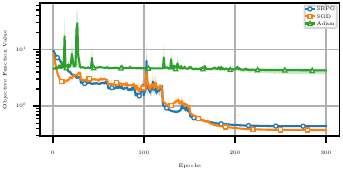}\par
(a) Objective function value
\end{minipage}
\hfill
\begin{minipage}[t]{0.49\textwidth}
\centering
\includegraphics{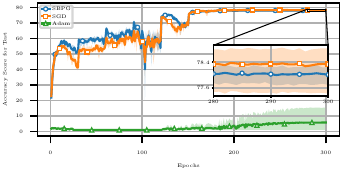}\par
(b) Test accuracy
\end{minipage}
\caption{CIFAR-100, Case~4: comparison of the best SBPG with SGD and Adam. For how to read the solid lines, bands, and enlarged views, see the beginning of Section~\ref{sec:NumericalExperiments}}
\label{fig:cifar100_case4_comparison}
\end{figure}

Fig.~\ref{fig:cifar100_case4_comparison} shows the results of the best SBPG, SGD, and Adam in Case 4.
The best SBPG was the setting with $\alpha_{\max} = 0.062$ and the cosine-annealing learning rate after warm-up.
The objective function value of SBPG decreased to almost the same level as that of SGD, and the final test accuracy of SBPG was about 0.5 percentage points lower than that of SGD.

%% file: sections/05_conclusion.tex
In this paper, we showed the convergence rates of SBPG under four settings of the batch size and the learning rate.
When the batch size is constant, a variance term remains in the upper bound (Theorem~\ref{thm:ConstantBatchSizeandDecayingLearningRate}), whereas when the batch size is increased, the variance term approaches $0$, and the expected squared norm of the stochastic Bregman gradient mapping approaches $0$ (Theorem~\ref{thm:Increasingbatchsizeanddecayinglearningrate}).
Moreover, when both the batch size and the learning rate are increased exponentially, this expected squared norm approaches $0$ faster than when they are increased polynomially (Theorem~\ref{thm:IncreasingBatchSizeandLearningRate}), and when warm-up is used, a term determined by the length of the warm-up remains in the upper bound (Theorem~\ref{thm:Warmup}).
In the numerical experiments using ResNet-18 with CIFAR-100 and CIFAR-10, the norm of the stochastic Bregman gradient mapping and the objective function value with the diminishing learning rate remained larger than those with the other learning rates.
This is consistent with the fact that $B_N$ in Theorem~\ref{thm:ConstantBatchSizeandDecayingLearningRate} and $B_N$ and $V_N$ in Theorem~\ref{thm:Increasingbatchsizeanddecayinglearningrate} are $O(1/\sqrt{N})$ for the diminishing learning rate and $O(1/N)$ for the other learning rates.
In addition, on CIFAR-100, the test accuracy of SBPG was about 1.5 percentage points lower than that of SGD in Case 1, but the difference from that of SGD was about 0.5 percentage points or less in Cases 2--4.
Furthermore, in Case 2 with the constant learning rate and in Case 4, the norm of the stochastic Bregman gradient mapping decreased in steps each time the batch size was increased.

%% file: sections/appendix_a.tex
\label{sec:appendix_Derivation_Algorithm}
We derive the stochastic Bregman proximal gradient method for problem~(\ref{eq:OptimizationProblemForDeepNural}). Let $\bm{W} = (\bm{W}_{1}, \ldots, \bm{W}_{L})$ be the parameters of the $L$ layers, and let $\tilde{\nabla}_{k,i}$ denote the $i$-th layer component of $\tilde{\nabla}_{k}$. Following \cite[(22)]{JMLR:v26:23-0657}, we use the layerwise kernel function
\begin{equation}
    \phi(\bm{W}) = \sum_{i=1}^{L} \phi_{i}(\bm{W}_{i}), \qquad \phi_{i}(\bm{W}_{i}) = \frac{1}{2}\| \bm{W}_{i} \|^{2} + \frac{\kappa}{r}\| \bm{W}_{i} \|^{r},
\end{equation}
where $\kappa > 0$ and $r \ge 2$. Since $\mathcal{D}_{\phi} = \sum_{i=1}^{L} \mathcal{D}_{\phi_{i}}$ and $\| \bm{W} \|^{2} = \sum_{i=1}^{L} \| \bm{W}_{i} \|^{2}$, the subproblem separates into the layers:
\begin{align}
    \bm{W}_{i}^{k+1} =& \argmin_{\bm{W}_{i}} \lambda \| \bm{W}_{i} \|^{2} + \langle \tilde{\nabla}_{k,i} , \bm{W}_{i} - \bm{W}_{i}^{k} \rangle + \frac{1}{\alpha_{k}} \mathcal{D}_{\phi_{i}} (\bm{W}_{i},\bm{W}_{i}^{k}) \\
    =& \argmin_{\bm{W}_{i}} \alpha_{k} \lambda \| \bm{W}_{i} \|^{2} + \langle \alpha_{k} \tilde{\nabla}_{k,i} , \bm{W}_{i} - \bm{W}_{i}^{k} \rangle + \mathcal{D}_{\phi_{i}} (\bm{W}_{i},\bm{W}_{i}^{k}) \\
    =& \argmin_{\bm{W}_{i}} \alpha_{k} \lambda \| \bm{W}_{i} \|^{2} + \langle \bm{p}_{i}^{k}, \bm{W}_{i} - \bm{W}_{i}^{k} \rangle + \phi_{i} (\bm{W}_{i}) \label{eq:subproblem}
\end{align}
for $i = 1, \ldots, L$, where $\bm{p}_{i}^{k} := \alpha_{k} \tilde{\nabla}_{k,i} - \nabla \phi_{i} (\bm{W}_{i}^{k})$. Then, the solution of (\ref{eq:subproblem}) is obtained by
Proposition~\ref{propsition:subproblem}.
\begin{proposition} \label{propsition:subproblem}
Given $\bm{p}_{i}^{k}$, let $\alpha_{k}$ and $\lambda$ be positive constants, and let $\phi_{i}(\bm{W}_{i}) = \|\bm{W}_{i}\|^{2}/2 + \|\bm{W}_{i}\|^{r}\,\kappa / r$, where $\kappa > 0$ and $r \ge 2$. A solution to (\ref{eq:subproblem}) is given by
\begin{equation}
    \bm{W}_{i}^{k+1} = - t_{i}^{*} \bm{p}_{i}^{k}, \label{eq:subproblem_solution}
\end{equation}
where $t_{i}^{*}$ is the unique positive real root of the equation
\begin{equation}
    \kappa \| \bm{p}_{i}^{k} \|^{r-2} t^{r-1} + (2 \alpha_{k} \lambda + 1)t - 1 = 0.
\end{equation}
\end{proposition}
\begin{proof}
    Since $\phi_{i}$ is convex and differentiable and $\alpha_{k}\lambda\|\cdot\|^{2}$ is strongly convex, the objective of (\ref{eq:subproblem}) is strongly convex and differentiable; hence it has a unique minimizer $\bm{W}_{i}^{k+1}$, which is characterized by the optimality condition
    \begin{equation}
        0 = \bm{W}_{i}^{k+1}(2 \alpha_{k} \lambda + 1 + \kappa \| \bm{W}_{i}^{k+1} \|^{r-2}) + \bm{p}_{i}^{k}.
    \end{equation}
    The optimality condition implies that $\bm{W}_{i}^{k+1} = - t \bm{p}_{i}^{k}$ for some $t>0$ and
    \begin{equation}
        \left\{ \kappa \| \bm{p}_{i}^{k} \|^{r-2} t^{r-1} + (2 \alpha_{k} \lambda + 1)t - 1 \right\} \bm{p}_{i}^{k}= 0.
    \end{equation}
    The function
    $g(t) := \kappa \| \bm{p}_{i}^{k} \|^{r-2} t^{r-1} + (2 \alpha_{k} \lambda + 1)t - 1$ satisfies $g(0) = -1 < 0$, is strictly increasing on $[0,+\infty)$, and satisfies $g(t) \to +\infty$ as $t \to +\infty$, so it has a unique positive root $t_{i}^{*}$.
    If $\bm{p}_{i}^{k} \neq \bm{0}$, then $g(t) = 0$, that is, $t = t_{i}^{*}$. If $\bm{p}_{i}^{k} = \bm{0}$, then $\bm{W}_{i}^{k+1} = \bm{0} = -t_{i}^{*}\bm{p}_{i}^{k}$. In both cases, $\bm{W}_{i}^{k+1} = -t_{i}^{*}\bm{p}_{i}^{k}$.
    This completes the proof of the proposition.
\end{proof}

%% file: sections/appendix_b.tex
\section{Results on CIFAR-10}\label{sec:appendix_cifar10}
The settings of the following numerical experiments are the same as those in Section~\ref{sec:NumericalExperiments}, except that the dataset is CIFAR-10.
In every Case, the test accuracy on CIFAR-10 was higher than that on CIFAR-100.

\subsection{Case 1: Constant batch size and decaying learning rate}\label{sec:appendix_cifar10_case1}
\begin{figure}[H]
\centering
\begin{minipage}[t]{0.49\textwidth}
\centering
\includegraphics{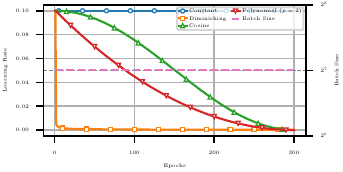}\par
(a) Learning rate and batch size
\end{minipage}
\hfill
\begin{minipage}[t]{0.49\textwidth}
\centering
\includegraphics{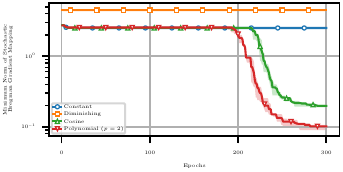}\par
(b) Minimum norm of stochastic Bregman gradient mapping
\end{minipage}

\medskip
\begin{minipage}[t]{0.49\textwidth}
\centering
\includegraphics{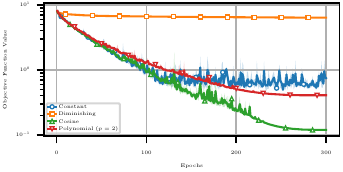}\par
(c) Objective function value
\end{minipage}
\hfill
\begin{minipage}[t]{0.49\textwidth}
\centering
\includegraphics{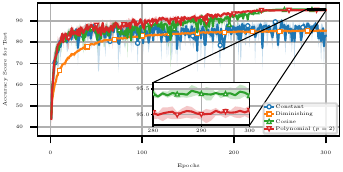}\par
(d) Test accuracy
\end{minipage}
\caption{CIFAR-10, Case~1: SBPG with all learning rate schedules. For how to read the solid lines, bands, and enlarged views, see the beginning of Section~\ref{sec:NumericalExperiments}}
\label{fig:cifar10_case1_sbpg}
\end{figure}

Fig.~\ref{fig:cifar10_case1_sbpg} shows the results for Case 1 on CIFAR-10, which exhibit almost the same trends as in Subsection~\ref{sec:exp_case1}.
The difference from CIFAR-100 is that the test accuracy of the diminishing learning rate is almost the same as that of the constant learning rate.

\begin{figure}[H]
\centering
\begin{minipage}[t]{0.49\textwidth}
\centering
\includegraphics{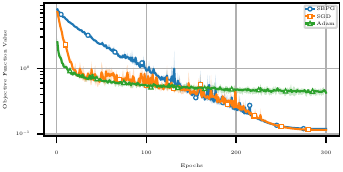}\par
(a) Objective function value
\end{minipage}
\hfill
\begin{minipage}[t]{0.49\textwidth}
\centering
\includegraphics{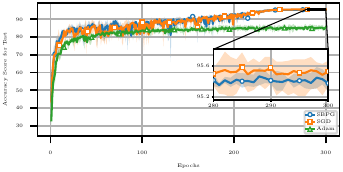}\par
(b) Test accuracy
\end{minipage}
\caption{CIFAR-10, Case~1: comparison of the best SBPG with SGD and Adam. For how to read the solid lines, bands, and enlarged views, see the beginning of Section~\ref{sec:NumericalExperiments}}
\label{fig:cifar10_case1_comparison}
\end{figure}

Fig.~\ref{fig:cifar10_case1_comparison} shows the results of the best SBPG, SGD, and Adam in Case 1.
The best SBPG was the setting with the cosine-annealing learning rate.
These results also exhibit the same trends as in Subsection~\ref{sec:exp_case1}.

\subsection{Case 2: Increasing batch size and decaying learning rate}\label{sec:appendix_cifar10_case2}
\begin{figure}[H]
\centering
\begin{minipage}[t]{0.49\textwidth}
\centering
\includegraphics{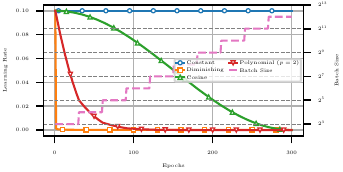}\par
(a) Learning rate and batch size
\end{minipage}
\hfill
\begin{minipage}[t]{0.49\textwidth}
\centering
\includegraphics{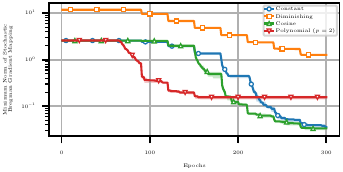}\par
(b) Minimum norm of stochastic Bregman gradient mapping
\end{minipage}

\medskip
\begin{minipage}[t]{0.49\textwidth}
\centering
\includegraphics{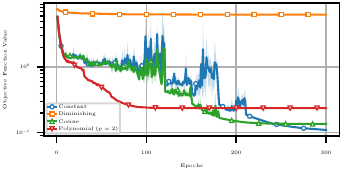}\par
(c) Objective function value
\end{minipage}
\hfill
\begin{minipage}[t]{0.49\textwidth}
\centering
\includegraphics{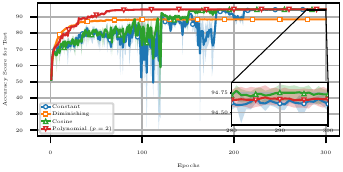}\par
(d) Test accuracy
\end{minipage}
\caption{CIFAR-10, Case~2: SBPG with all learning rate schedules. For how to read the solid lines, bands, and enlarged views, see the beginning of Section~\ref{sec:NumericalExperiments}}
\label{fig:cifar10_case2_sbpg}
\end{figure}

Fig.~\ref{fig:cifar10_case2_sbpg} shows the results for Case 2 on CIFAR-10, which exhibit the same trends as in Subsection~\ref{sec:exp_case2}.
The difference from CIFAR-100 is that gnorm for the cosine-annealing learning rate and that for the constant learning rate decreased to almost the same value.

\begin{figure}[H]
\centering
\begin{minipage}[t]{0.49\textwidth}
\centering
\includegraphics{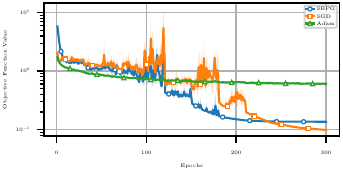}\par
(a) Objective function value
\end{minipage}
\hfill
\begin{minipage}[t]{0.49\textwidth}
\centering
\includegraphics{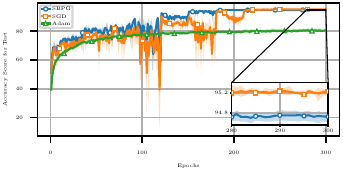}\par
(b) Test accuracy
\end{minipage}
\caption{CIFAR-10, Case~2: comparison of the best SBPG with SGD and Adam. For how to read the solid lines, bands, and enlarged views, see the beginning of Section~\ref{sec:NumericalExperiments}}
\label{fig:cifar10_case2_comparison}
\end{figure}

Fig.~\ref{fig:cifar10_case2_comparison} shows the results of the best SBPG, SGD, and Adam in Case 2.
The best SBPG was the setting with the cosine-annealing learning rate.
These results also exhibit the same trends as in Subsection~\ref{sec:exp_case2}.

\subsection{Case 3: Increasing batch size and learning rate}\label{sec:appendix_cifar10_case3}
\begin{figure}[H]
\centering
\begin{minipage}[t]{0.49\textwidth}
\centering
\includegraphics{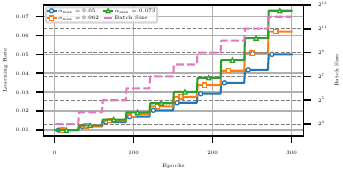}\par
(a) Learning rate and batch size
\end{minipage}
\hfill
\begin{minipage}[t]{0.49\textwidth}
\centering
\includegraphics{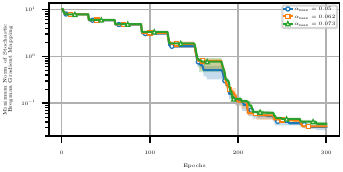}\par
(b) Minimum norm of stochastic Bregman gradient mapping
\end{minipage}

\medskip
\begin{minipage}[t]{0.49\textwidth}
\centering
\includegraphics{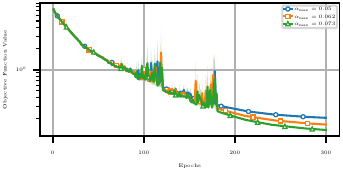}\par
(c) Objective function value
\end{minipage}
\hfill
\begin{minipage}[t]{0.49\textwidth}
\centering
\includegraphics{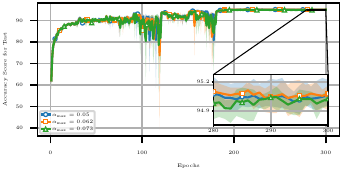}\par
(d) Test accuracy
\end{minipage}
\caption{CIFAR-10, Case~3: SBPG with the three values of $\alpha_{\max}$. For how to read the solid lines, bands, and enlarged views, see the beginning of Section~\ref{sec:NumericalExperiments}}
\label{fig:cifar10_case3_sbpg}
\end{figure}

Fig.~\ref{fig:cifar10_case3_sbpg} shows the results for Case 3 on CIFAR-10, which exhibit the same trends as in Subsection~\ref{sec:exp_case3}.
The difference from CIFAR-100 is that the final objective function value was smaller for larger $\alpha_{\max}$.

\begin{figure}[H]
\centering
\begin{minipage}[t]{0.49\textwidth}
\centering
\includegraphics{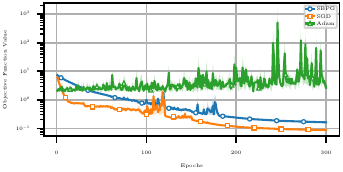}\par
(a) Objective function value
\end{minipage}
\hfill
\begin{minipage}[t]{0.49\textwidth}
\centering
\includegraphics{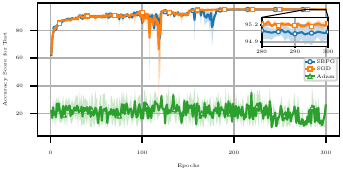}\par
(b) Test accuracy
\end{minipage}
\caption{CIFAR-10, Case~3: comparison of the best SBPG with SGD and Adam. For how to read the solid lines, bands, and enlarged views, see the beginning of Section~\ref{sec:NumericalExperiments}}
\label{fig:cifar10_case3_comparison}
\end{figure}

Fig.~\ref{fig:cifar10_case3_comparison} shows the results of the best SBPG, SGD, and Adam in Case 3.
The best SBPG was the setting with $\alpha_{\max} = 0.062$.
Unlike on CIFAR-100, SGD was stable until the end, and the test accuracy of SGD was slightly higher than that of SBPG.

\subsection{Case 4: Increasing batch size and warm-up decaying learning rate}\label{sec:appendix_cifar10_case4}
\begin{figure}[H]
\centering
\begin{minipage}[t]{0.49\textwidth}
\centering
\includegraphics{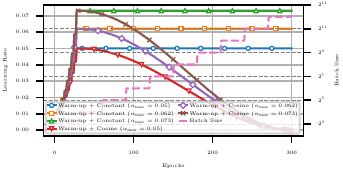}\par
(a) Learning rate and batch size
\end{minipage}
\hfill
\begin{minipage}[t]{0.49\textwidth}
\centering
\includegraphics{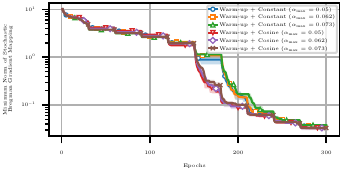}\par
(b) Minimum norm of stochastic Bregman gradient mapping
\end{minipage}

\medskip
\begin{minipage}[t]{0.49\textwidth}
\centering
\includegraphics{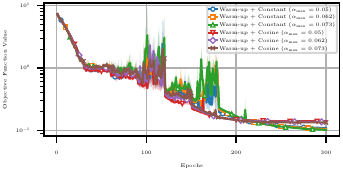}\par
(c) Objective function value
\end{minipage}
\hfill
\begin{minipage}[t]{0.49\textwidth}
\centering
\includegraphics{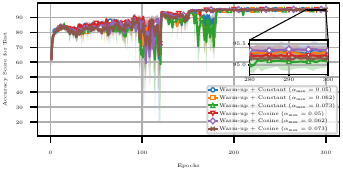}\par
(d) Test accuracy
\end{minipage}
\caption{CIFAR-10, Case~4: SBPG with all learning rate schedules. For how to read the solid lines, bands, and enlarged views, see the beginning of Section~\ref{sec:NumericalExperiments}}
\label{fig:cifar10_case4_sbpg}
\end{figure}

Fig.~\ref{fig:cifar10_case4_sbpg} shows the results for Case 4 on CIFAR-10, which exhibit the same trends as in Subsection~\ref{sec:exp_case4}.

\begin{figure}[H]
\centering
\begin{minipage}[t]{0.49\textwidth}
\centering
\includegraphics{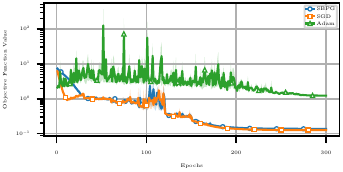}\par
(a) Objective function value
\end{minipage}
\hfill
\begin{minipage}[t]{0.49\textwidth}
\centering
\includegraphics{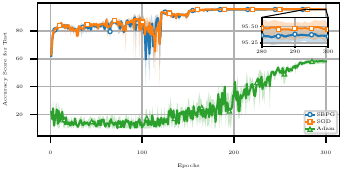}\par
(b) Test accuracy
\end{minipage}
\caption{CIFAR-10, Case~4: comparison of the best SBPG with SGD and Adam. For how to read the solid lines, bands, and enlarged views, see the beginning of Section~\ref{sec:NumericalExperiments}}
\label{fig:cifar10_case4_comparison}
\end{figure}

Fig.~\ref{fig:cifar10_case4_comparison} shows the results of the best SBPG, SGD, and Adam in Case 4.
The best SBPG was the setting with $\alpha_{\max} = 0.062$ and the cosine-annealing learning rate after warm-up.
These results exhibit the same trends as in Subsection~\ref{sec:exp_case4}.